\documentclass[11pt]{amsart}
\usepackage{graphicx,mathrsfs}
\usepackage{amsmath,amsfonts,amssymb,amscd,mathtools}
\usepackage{booktabs,array,tikz,placeins,needspace,microtype}
\usetikzlibrary{arrows.meta,calc,positioning}
\selectcolormodel{gray}
\usepackage{xurl}
\usepackage[hidelinks]{hyperref}
\numberwithin{equation}{section}
\newtheorem{theorem}{Theorem}[section]
\newtheorem{proposition}[theorem]{Proposition}
\newtheorem{lemma}[theorem]{Lemma}

\theoremstyle{definition}
\newtheorem{definition}[theorem]{Definition}
\theoremstyle{remark}
\newtheorem{remark}[theorem]{Remark}
\renewcommand{\leq}{\leqslant}
\renewcommand{\geq}{\geqslant}
\newcommand{\HH}{\mathbf H^2_{\mathbb C}}
\newcommand{\CC}{\mathbb C}
\newcommand{\RR}{\mathbb R}
\newcommand{\ZZ}{\mathbb Z}
\newcommand{\ii}{\mathrm i}
\newcommand{\I}{\mathcal I}
\newcommand{\ip}[2]{\langle #1,#2\rangle}
\DeclareMathOperator{\SU}{SU}
\DeclareMathOperator{\PU}{PU}
\DeclareMathOperator{\Stab}{Stab}
\DeclareMathOperator{\Ext}{Ext}
\usepackage{marginnote}

\title[Uniformization with rank-two peripheral holonomy]
{A spherical CR uniformization with rank-two peripheral holonomy}

\author[J. Ma]{Jiming Ma}
\address{School of Mathematical Sciences, Fudan University, Shanghai, China}
\email{majiming@fudan.edu.cn}
\author[B. Xie]{Baohua Xie}
\address{School of Mathematics, Hunan University, Changsha, China}
\address{Research Institute of Hunan University, Chongqing, China}
\email{xiexbh@hnu.edu.cn}

\hypersetup{pdftitle={A spherical CR uniformization with rank-two peripheral holonomy}}
\begin{document}
	\date{Nov. 15, 2026}
\begin{abstract}
We construct the first example of a rank-two spherical CR uniformization of a cusped hyperbolic 3-manifold, namely the complement of the six-component hyperbolic link \texttt{L12n2256} in \(S^3\). Its holonomy group is isomorphic to \(\mathbb{Z}^{2}*\mathbb{Z}^{2}\). Four of the peripheral torus groups have faithful rank-two holonomy, while the remaining two have infinite cyclic parabolic holonomy. In the course of this construction, the manifold is decomposed into four regular ideal octahedra; this decomposition is also used to show that the manifold admits a real hyperbolic structure.

\end{abstract}

\maketitle

\section{Introduction}\label{sec:introduction}

The complete hyperbolic structure on a cusped hyperbolic three-manifold
represents the fundamental group of each cusp torus by two independent
Euclidean translations. What becomes of these two generators in a
spherical CR uniformization of the same manifold? In the classical
examples one primitive slope has trivial holonomy and the image of the
torus group is infinite cyclic. We construct a spherical CR uniformization of the complement of the six-component hyperbolic link \texttt{L12n2256} in \(S^3\), for which four of the six torus groups have faithful rank-two holonomy.

\subsection{Spherical CR uniformizations and their cusps}
The boundary of the complex hyperbolic plane $\HH$ is a three-sphere
with a natural CR structure preserved by $\PU(2,1)$; see
Goldman~\cite{Goldman}. A discrete group $G<\PU(2,1)$ acts properly
discontinuously on the complement $\Omega(G)$ of its limit set $\Lambda(G)$.
If this action is free, the quotient $\Omega(G)/G$, the
\emph{manifold at infinity}, inherits a spherical CR structure.
Identifying a three-manifold $M$ with this quotient gives a \emph{spherical
CR uniformization} of $M$. For a cusp torus $T$ of $M$, the
peripheral holonomy is the restriction to $\pi_1(T)$ of the holonomy
representation $\pi_1(M)\to G$. We use \emph{peripheral rank} for the
rank of its image.

One route to a uniformization begins with a complex hyperbolic
triangle group. Goldman and Parker studied deformations of
the ideal triangle group through groups generated by complex
reflections~\cite{GP}. At the end of the discrete deformation interval,
Schwartz identified the orbifold at infinity of the limiting group,
up to commensurability, with the Whitehead link complement. His work
gave the first spherical CR uniformization of that link
complement~\cite{SchwartzWhitehead,SchwartzSurgery}. His subsequent
surgery theory related changes in the peripheral holonomy to
topological Dehn fillings of the manifold at infinity~\cite{SchwartzSurgery}.
The peripheral image of each of the two tori in the Whitehead link example
is generated by one parabolic element~\cite[Section~2.4]{AcostaLimit}.

A different construction begins with CR ideal tetrahedra. Falbel's
gluings gave branched spherical CR structures on the figure-eight knot
and Whitehead link complements~\cite{Falbel}. For the figure-eight
knot, Deraux and Falbel constructed in 2015 a fundamental polyhedron
and identified its manifold at infinity with the knot complement. The
resulting uniformization has cyclic unipotent peripheral
holonomy~\cite{DF}. Deraux deformed this structure through a
one-parameter family in which the peripheral generator can acquire a
rotational part while remaining parabolic~\cite{Deraux}. The
peripheral image remains cyclic throughout the family.


Parker and Will found another uniformization of the Whitehead link on
the boundary of their complex hyperbolic Riley slice~\cite{PW}. Starting from this uniformization, Acosta obtained uniformizations of infinitely many Dehn fillings of one cusp of the Whitehead link, including the figure-eight knot complement~\cite{AcostaWhitehead}.
The construction uses a fundamental domain in addition to the local
extension of spherical CR structures over fillings~\cite{AcostaSurgery}.
In 2022, Acosta observed that in every uniformization of a cusped
hyperbolic $3$--manifold known at the time, each peripheral image
was generated by a single parabolic element. Under the cyclic unipotent
hypothesis, he proved that the cusp is the quotient of a horotube by
its peripheral generator~\cite[Proposition~2.4]{AcostaLimit}. One
direction on the peripheral torus already closes in the developed
horotube; the other closes after applying the generator.

Examples with several cusps give a finer test of this pattern. Jiang,
Wang and Xie identified the two-cusped manifold \texttt{s782} as a
manifold at infinity~\cite{JWX}. Ma and Xie identified
\texttt{m038} and \texttt{s090} at infinity~\cite{MaXie}, and obtained
the magic three-manifold and the two-cusped manifold \texttt{m295}
by studying complex hyperbolic triangle groups~\cite{Magic}.
Ma, Xie and Xu identified the four-component chain link by cutting the ideal boundary of a Ford domain along disks compatible with its side
pairings~\cite{ChainLinks}. More recently, comparing the polyhedra
before and after filling has given a sequence of uniformizations
obtained from \texttt{s782}~\cite{MaXieSequence}. Parker~\cite[slides~17--20]{ParkerTalk} reports Quijas's announced
uniformizations for rotational $p$-chain links, $3\le p\le9$; the
details of Quijas's construction appear in~\cite{Quijas}.
Remark~\ref{rem:chainconventions} distinguishes these chain-link conventions from the link used here.

The distinction between the rank of the holonomy group and that of
a peripheral image is especially visible for the Borromean rings.
Ma and Xie start with a three-fold cover of the Parker--Will
uniformization, deform its holonomy, and fill along a peripheral
kernel slope. The resulting group is free on two generators, but the
three peripheral images in the Borromean rings complement are all
infinite cyclic and unipotent~\cite{Borromean}. Thus even a free
holonomy group of rank two gives rank-one cusps in that construction.
The question here is whether two independent elements of a
\emph{single} peripheral torus group can survive. A finite cover of
a rank-one cusp still has cyclic image, so passing to such a cover
alone cannot produce the required example.


There is also a broader usage of uniformization in which the developing
image may be a proper invariant open subset of the ordinary set.
Falbel, Guilloux and Will~\cite{FGW} construct such structures on
drilled unit tangent bundles of hyperbolic surfaces, including cusped
hyperbolic three-manifolds. The drilled ends have cyclic loxodromic
peripheral image. 


\subsection{A uniformization with rank-two peripheral holonomy}
The goal of this paper is to find a spherical CR uniformization of a complete
finite-volume cusped real hyperbolic 3-manifold with a faithful rank-two
peripheral image.

We seek a rank-two parabolic group of $\PU(2,1)$ whose translates of one isometric
sphere have disjoint interiors and only finitely many ideal contacts
modulo the stabilizer of infinity $q_{\infty}$. A vertical Heisenberg translation commutes
with a  horizontal translation, so these two directions provide
the required cusp group. We normalize the principal isometric sphere
to have a center $(0,0)$ and a radius $\sqrt2$, and choose the 
complex reflection of order-two $R$ exchanging $(0,0)$ and $q_\infty$.
Its spinal sphere has equation
\[
 |z|^4+t^2=4.
\]
The points $(\pm\sqrt2,0)$ on the real axis and $(0,\pm2)$ on the
$t$-axis suggest the translation periods: identifying the opposite
points $(\pm\sqrt2,0)$ gives $A=T_{(2\sqrt2,0)}$, and identifying
$(0,2)$ with $(0,-2)$ gives $P=T_{(0,4)}$. Thus these periods are
fixed by the desired four tangencies. Section~\ref{sec:ford} proves
that these are all the contacts and that there are no intersections
in $\HH$. In the Siegel normalization of
Section~\ref{sec:background}, the three matrices are
\begin{equation}\label{eq:generators}
 A=\begin{pmatrix}1&-2\sqrt2&-4\\0&1&2\sqrt2\\0&0&1\end{pmatrix},\quad
 P=\begin{pmatrix}1&0&2\ii\\0&1&0\\0&0&1\end{pmatrix},\quad
 R=\begin{pmatrix}0&0&1\\0&-1&0\\1&0&0\end{pmatrix}.
\end{equation}
We use the same letters for their projective actions on $\HH$ and write
\[
 H=\langle A,P\rangle,\qquad
 \Gamma=\langle A,P,R\rangle,\qquad
 \Gamma_0=\langle A,P,RAR,RPR\rangle.
\]
The common fixed point of $A$ and $P$ is $q_\infty=[1,0,0]^T \in \partial \HH$.
Proposition~\ref{prop:poincare-conditions} shows that
$\Gamma=H*\langle R\rangle$ and
$\Stab_\Gamma(q_\infty)=H\cong\ZZ^2$.
The subgroup $\Gamma_0$ is the index-two kernel of the character
$\Gamma\to\ZZ/2$ sending $A,P$ to $0$ and $R$ to $1$.

\Needspace{6\baselineskip}
The main result of this paper is 
\begin{theorem}\label{thm:main}
The group $\Gamma_0 < \PU(2,1)$ is discrete and torsion-free, with
$\Gamma_0\cong\ZZ^2*\ZZ^2$. Its 3-manifold at infinity
$M=\Omega(\Gamma_0)/\Gamma_0$ is homeomorphic to the complement of the link 
\texttt{L12n2256} in $S^3$. For the induced spherical CR structure on $M$,
four peripheral torus groups have faithful rank-two holonomy and
the remaining two have infinite cyclic parabolic holonomy.
\end{theorem}

The link \texttt{L12n2256} is shown in Figure~\ref{fig:linkdiagram}, with
the notation of the SnapPy link tables~\cite{SnapPy}. At the four faithful cusps of $M$, one generator is a vertical Heisenberg
translation and the other has nonzero horizontal displacement.
Thus every nontrivial torus slope has nontrivial holonomy at these
ends. At the remaining two cusps of $M$, the cyclic peripheral images are
conjugate to \(\langle RA^{-1}RA\rangle\) and \(\langle(PR)^2\rangle\),
generated respectively by a regular unipotent element and a screw-parabolic
element.
To the best of our knowledge, this gives the first
spherical CR uniformization of a complete finite-volume cusped real
hyperbolic three-manifold with a faithful rank-two peripheral image.


\subsection{The Ford domain of $\Gamma$}

As an abstract group, \(\Gamma_0 \cong \mathbb{Z}^2 * \mathbb{Z}^2\). One would
like to construct its Ford domain for the action on \(\HH\). However,
\(\Gamma_0\) contains two conjugacy classes of rank-two unipotent subgroups and
two conjugacy classes of rank-one parabolic subgroups, so its Ford domain is
rather complicated. We therefore study the Ford domain of \(\Gamma\) instead:
\(\Gamma\) has one conjugacy class of rank-two unipotent subgroups and two
conjugacy classes of rank-1 parabolic subgroups, and its Ford domain is
easier to handle than that of \(\Gamma_0\). Moreover,
\(\Omega(\Gamma)/\Gamma_0\) is a double cover of \(\Omega(\Gamma)/\Gamma\).
 We therefore first construct a Ford domain for \(\Gamma\) as an
intermediate step toward understanding the topology of \(M\).


A diagonal conjugacy puts the matrices $\{P, A, R\}$ into the arithmetic group preserving an
integral Hermitian form over $\ZZ[\ii]$, so discreteness of $\Gamma$ follows from
this integral realization. The geometric problem is to find a
fundamental domain and determine the identifications on its sides.
We use the Ford domain  based at the common fixed point $q_\infty$
of $P$ and $A$. It is the common closed exterior of the isometric
spheres of elements that do not fix $q_\infty$, as
in~\cite[Section~2.4]{PW}. Below we specify the spheres supporting its side. Let $\I(R)$ be the isometric sphere of $R$, and let
$\Ext(\I(R))$ denote its closed exterior, using the Hermitian
definition recalled in Section~\ref{sec:background}.
In horospherical coordinates $(x+\ii y,t,u)$ of $\HH$, the action of $H$
becomes translation by independent periods in $x$ and $t+2xy$.

The main technical result of this paper is
\begin{theorem}\label{thm:fordmain}
The  Ford domain of $\Gamma$ based at $q_\infty$ is
\begin{equation}\label{eq:mainford}
 \mathcal F
 =\bigcap_{m,n\in\ZZ}\Ext\bigl(P^nA^m \I(R)\bigr).
\end{equation}
Every isometric  sphere $P^nA^m \I(R)$ in this family supports a side of $\mathcal F$, so there is exactly one
$H$-orbit of  sides. Distinct isometric spheres are disjoint in $\HH$. At the ideal boundary, each meets exactly four others, one tangency point each, with no triple contacts.
\end{theorem}


The reader is referred to Figure~\ref{fig:I-R-orbit} for a sketch of
the Ford domain $\mathcal F$ for $\Gamma$. The translation period
\[
\mathcal T=\{(x+y \ii,t)\in\mathbb{C}\times\mathbb{R}: |x|\le\sqrt2,\quad |t+2xy|\le 2\}
\]
has its two pairs of infinite sides paired by $A$ and $P$, respectively. 



\subsection{Proof of the two theorems}
For Theorem~\ref{thm:fordmain}, the isometric sphere inequalities give all four ideal tangencies and exclude every other intersection. We verify the side-pairing conditions and show that the contact cycles are parabolic. The Poincar\'e polyhedron theorem then gives the Ford domain and the group presentation. The induced boundary identifications provide the starting point for the topological construction of
$M = \Omega(\Gamma)/\Gamma_0$.



To prove Theorem~\ref{thm:main}, we choose another period $\mathcal T_*$ of $H$ on the Heisenberg group, then we make an explicit topological model $\mathcal R$ of a fundamental domain of $\Gamma$ on $\Omega(\Gamma)$, see Lemma~\ref{lem:direct-fibres}. Then we cut the ideal boundary of a fundamental region for $\Gamma$ along marked disks on the Heisenberg space. Reassembling its corner pieces gives four square pyramids. Since $[\Gamma:\Gamma_0]=2$, we include their $R$-images as well. The resulting eight pyramids are paired along their bases to form four octahedral balls.  Subdividing along their apex diagonals gives sixteen tetrahedra. Their face pairings are combinatorially isomorphic to those of \texttt{L12n2256} in SnapPy; we record the gluing pattern explicitly.
The same decomposition also gives a complete finite-volume hyperbolic metric on $M$.


Section~\ref{sec:background} fixes the Hermitian conventions and
recalls the definition and basic properties of Ford domains. Section~\ref{sec:construction} gives the
matrix calculations, proves discreteness and identifies the parabolic
elements. Section~\ref{sec:ford} establishes the propositions on isometric
sphere intersections, reads the contact stabilizers from the
side-pairing cycles, and verifies the conditions of the Poincar\'e
polyhedron theorem, thereby proving Theorem~\ref{thm:fordmain}. Section~\ref{sec:topology} describes the ordinary
quotient, carries out the marked comparison and the cut-and-paste
construction, and identifies the link complement and its peripheral
CR holonomy, thereby proving Theorem~\ref{thm:main}.

\subsection*{Acknowledgements}
J.~Ma was supported by National Natural Science Foundation
of China (No.~12671086). B.~Xie was supported by the Natural Science Foundation of Chongqing (No.~CSTB2026NSCQ-GPX1232).

\textbf{AI declaration.}
ChatGPT (OpenAI) was used for symbolic computation in Section~\ref{sec:topology}, assisting with drawing some figures, and proofreading. The mathematical ideas are entirely the authors', and the authors take full responsibility for the content.

\section{Background}\label{sec:background}

We fix the Siegel-model conventions used in the construction.
Our definition of an isometric sphere follows Parker and Will
\cite[Section~2.4]{PW}.

\subsection{The Siegel model}

On $\CC^3$ consider the Hermitian form
\[
 J=\begin{pmatrix}0&0&1\\0&1&0\\1&0&0\end{pmatrix},
 \qquad \ip{v}{w}=w^*Jv.
\]
It is linear in the first variable and conjugate linear in the second.
The \emph{complex hyperbolic plane} $\HH$ is the space of negative complex
lines, and its \emph{ideal boundary}  $\partial_\infty\HH$ is the space of null
lines. The latter is a three-sphere. The group of holomorphic isometries
is $\PU(2,1)$, obtained by projectivizing
\[
 \SU(J)=\{g\in\mathrm{SL}_3(\CC):g^*Jg=J\}.
\]
We use the same letter for an isometry and a chosen lift to $\SU(J)$.


Let $q_\infty=[1,0,0]^T$. In matrix expressions and Hermitian products,
the same notation denotes its fixed lift $(1,0,0)^T$.
Every point of the closed Siegel model of $\HH$ other than $q_\infty$ has the
normalized lift
\begin{equation}\label{eq:lift}
 Z=Z(z,t,u)=\begin{pmatrix}(-|z|^2-u+\ii t)/2\\z\\1\end{pmatrix},
 \qquad z\in\CC,\quad t\in\RR,\quad u\ge0.
\end{equation}
Since $\ip{Z}{Z}=-u$, the interior  $\HH$ corresponds to $u>0$, and the finite ideal boundary of $\HH$ corresponds to $u=0$. We write $z=x+\ii y$.

\subsection{Classification of isometries}

A nonidentity isometry of $\HH$ is \emph{elliptic} if it fixes a point of $\HH$,
\emph{parabolic} if it has no interior fixed point and fixes exactly one ideal
point, and \emph{loxodromic} if it has no interior fixed point and fixes exactly
two ideal points. In terms of a lift to $\SU(J)$, elliptic elements are
semisimple with all eigenvalues of modulus one, parabolic elements are
nonsemisimple with all eigenvalues of modulus one, and loxodromic
elements have an eigenvalue off the unit circle; see \cite{Goldman}.

A parabolic element is \emph{unipotent} if it admits a unipotent matrix lift.
Such a lift is \emph{regular unipotent} when $(g-I)^3=0$ and $(g-I)^2\ne0$,
and is \emph{two-step unipotent} when $(g-I)^2=0$ and $g\ne I$.
A \emph{screw-parabolic} element has a lift with two distinct unit-modulus
eigenvalues: the repeated eigenvalue has a nontrivial Jordan block.
The classification is projective; in the displayed nilpotence conditions
we always choose the unipotent lift.
Every parabolic element preserves the horospheres based at its unique
fixed point. The order-two element $R$ in \eqref{eq:generators}  is elliptic;
the subgroup used for the manifold at infinity will be torsion-free.

\subsection{The Heisenberg group and the Cygan metric}

The finite ideal boundary of $\HH$ is identified with the Heisenberg group
$\CC\times\RR$, whose product is
\begin{equation*}
 (z,t)(w,s)=(z+w,t+s+2\operatorname{Im}(z\overline w)).
\end{equation*}
Left translation by $(w,s)$ is represented by
\begin{equation}
 T_{(w,s)}=
 \begin{pmatrix}
  1&-\overline w&(-|w|^2+\ii s)/2\\
  0&1&w\\0&0&1
 \end{pmatrix}.
 \label{eq:Tws}
\end{equation}
These matrices fix the chosen lift of $q_\infty$ and preserve each horosphere centered
at $q_\infty$.

We use the \emph{Cygan metric}
\begin{equation*}
 d_{\rm Cyg}((z,t),(w,s))
 =\bigl(|z-w|^4+(t-s+2\operatorname{Im}(z\overline w))^2\bigr)^{1/4}.
\end{equation*}
It is invariant under Heisenberg translations. A Cygan sphere of radius
$r$ and center $(w,s)$ extends into the Siegel model of $\HH$ as
\begin{equation}\label{eq:cygan-sphere}
 (|z-w|^2+u)^2+(t-s+2\operatorname{Im}(z\overline w))^2=r^4.
\end{equation}
Its closed ball is defined by replacing equality with $\le$.
When discussing ideal contacts, we include the part of this ball with
$u=0$.

\subsection{Isometric spheres}

Let $g\in\SU(J)$ satisfy $gq_\infty\ne q_\infty$. Its \emph{isometric sphere}
and \emph{closed exterior} are
\begin{align}
 \I(g)&=\{[Z]\in\HH\cup\partial_\infty\HH:
       |\ip{Z}{q_\infty}|=|\ip{Z}{g^{-1}q_\infty}|\},\label{eq:sphere}\\
 \Ext(\I(g))&=\{[Z]\in\HH:
       |\ip{Z}{q_\infty}|\le|\ip{Z}{g^{-1}q_\infty}|\}.
       \notag
\end{align}
These conditions do not depend on the choice of the lift $Z$.
We include the ideal boundary in $\I(g)$; its part in
$\partial_\infty\HH$ is called the \emph{spinal sphere}. The exterior
is taken in $\HH$; its ideal part is given
by the same inequality on null lines. Sides of a polyhedron in $\HH$ always
mean the parts of these isometric spheres in $\HH$.

If the last row of $g$ is $(c,d,e)$, then $c\ne0$ and
$g^{-1}q_\infty=(\overline e,\overline d,\overline c)^T$.
Normalizing this null vector gives the center $g^{-1}q_\infty$.
Consequently the center and radius of $\I(g)$ are
\begin{equation*}
 \left(\frac{\overline d}{\overline c},
       2\operatorname{Im}\frac{\overline e}{\overline c}\right),
 \qquad \sqrt{\frac{2}{|c|}},
\end{equation*}
respectively.
In particular, $\I(g)$ has equation~\eqref{eq:cygan-sphere} with these
data. The factor $2$ in the radius comes from the normalization
in~\eqref{eq:lift}.

The Hermitian definition also gives the sphere transformations needed
below. The map $g$ takes $\I(g)$ to $\I(g^{-1})$ and exchanges their
interiors and exteriors. If $h\in\SU(J)$ fixes the chosen lift of $q_\infty$, then
\begin{equation}\label{eq:sphere-transformations}
 \I(hg)=\I(g),\qquad \I(gh)=h^{-1}\I(g),
 \qquad \I(hgh^{-1})=h\I(g).
\end{equation}
For example, the first two identities follow by using $h^{-1}q_\infty=q_\infty$
and preservation of the Hermitian form in~\eqref{eq:sphere}.
The assertion about interiors and exteriors follows from
\[
 |\ip{gZ}{q_\infty}|=|\ip{Z}{g^{-1}q_\infty}|,
 \qquad |\ip{gZ}{gq_\infty}|=|\ip{Z}{q_\infty}|.
\]

\subsection{Ford domains and the Poincar\'e polyhedron theorem}

For a discrete group $G < \PU(2,1)$, suppose that the chosen lifts of its infinity
stabilizer $G_\infty$ fix the chosen lift of $q_\infty$. The Ford domain based at $q_\infty$ is
\begin{equation*}
 \mathcal F_G=
 \{[Z]\in\HH:|\ip{Z}{q_\infty}|\le|\ip{Z}{g^{-1}q_\infty}|
                    \text{ for every }g\in G\}.
\end{equation*}
The inequalities from $G_\infty$ are identities, so this is the common
closed exterior of the isometric spheres of elements that do not fix
$q_\infty$. It is invariant under $G_\infty$. To obtain a fundamental
domain for $G$, one must also cut $\mathcal F_G$ by a fundamental region for this
stabilizer.

We use the coset form of the Poincar\'e polyhedron theorem
\cite[Theorem~5.1]{PW}. Its hypotheses consist of a locally finite
polyhedron, side pairings with local tiling across each side, a
compatible symmetry group with finitely many facet orbits, the ridge
cycle conditions, and consistent horoballs at ideal vertices.
Its conclusions give a tessellation indexed by cosets of the symmetry
group, discreteness, and the presentation determined by symmetry,
side-pairing and cycle relations. In our application the symmetry
group is $H$; the principal sides have no ridges in $\HH$, and we
verify the horoball condition at their ideal tangencies explicitly.

For later use, the \emph{limit set} $\Lambda(G)$ is the set of accumulation
points on $\partial_\infty\HH$ of an interior orbit. Its complement
$\Omega(G)$ is the \emph{domain of discontinuity}. If $G$ is torsion-free,
then $\Omega(G)/G$ is a spherical CR three-manifold. The description
of an interior Ford domain must therefore be supplemented by the
description of its ordinary ideal boundary and the identifications
there.

\section{Construction of the group $\Gamma$}\label{sec:construction}

The generators of the group $\Gamma$  in~\eqref{eq:generators} are the Heisenberg translations
$A=T_{(2\sqrt2,0)}$, $P=T_{(0,4)}$ and the involution $R$.
They preserve $J$ and have determinant one. The element $A$ is regular
unipotent, while $P$ is two-step unipotent; both fix $q_\infty$.
The two translations commute, and their products are
\begin{equation*}
 P^nA^m=
 \begin{pmatrix}
  1&-2\sqrt2m&-4m^2+2\ii n\\0&1&2\sqrt2m\\0&0&1
 \end{pmatrix},\qquad m,n\in\ZZ.
\end{equation*}
Multiplication adds the two integer parameters, and the matrix is
the identity exactly when $m=n=0$. Thus $H\cong\ZZ^2$.
Its action in the coordinates of~\eqref{eq:lift} is
\[
 (z,t,u)\longmapsto(z+2\sqrt2m, \ t+4n-4\sqrt2m\operatorname{Im}z, \ u).
\]
The real-valued function $t+2xy$ is invariant under $A$ and
increases by $4$ under $P$. Hence a closed translation period of $H$ in $\mathbb{C}\times \mathbb{R}$ is
\begin{equation}
 \mathcal T=\{|x|\le\sqrt2,\quad |t+2xy|\le2\}.
 \label{eq:def-T}
\end{equation}
Its two pairs of sides, $x=\pm\sqrt2$ and $t+2xy=\pm 2$, are paired
by $A$ and $P$, respectively.
The region $\{|x|\le\sqrt2,\ |t|\le2\}$ is also an orbit fundamental
region, but its $x$-faces require subdivision among the maps $P^nA$. Section~\ref{subsec:boundaryballs} extends the spherical edges to cut
the Ford domain, so that a whole principal spherical face is retained
together with the individual side pairings $A$, $P$ and $R$.

\Needspace{6\baselineskip}
\begin{lemma}\label{lem:discrete}
The group $\Gamma=\langle A,P,R\rangle$ is discrete.
\end{lemma}
\begin{proof}
Let $D=\operatorname{diag}(1,\sqrt2,1)$. Then
\[
 D^{-1}AD=\begin{pmatrix}1&-4&-4\\0&1&2\\0&0&1\end{pmatrix},
 \qquad D^{-1}PD=P,\qquad D^{-1}RD=R.
\]
These matrices have Gaussian integral entries and preserve the
Hermitian form
\[
 J'=D^*JD=\begin{pmatrix}0&0&1\\0&2&0\\1&0&0\end{pmatrix}.
\]
The Gaussian integral matrices form a discrete subset of
$\mathrm M_3(\CC)$. Hence the subgroup preserving $J'$ is discrete,
as is its conjugate $\Gamma$.
\end{proof}

The full stabilizer of $q_\infty$ and the relations in $\Gamma$ will
follow from the configuration of isometric spheres described in the
next section. 



Let
\[
 p_0=(\sqrt2,0),\quad p_1=(0,2),\quad
 p_2=(-\sqrt2,0),\quad p_3=(0,-2)
\]
in $\mathbb{C} \times \mathbb{R}$.
These will be the horizontal and vertical contacts of the principal
sphere in Section~\ref{sec:ford}.
The involution $R$ fixes $p_0$ and $p_2$ individually and exchanges
$p_1$ with $p_3$.

The two contact return maps have matrices
\begin{equation*}
 RA^{-1}RA=\begin{pmatrix}
 1&-2\sqrt2&-4\\2\sqrt2&-7&-6\sqrt2\\-4&6\sqrt2&9
 \end{pmatrix},\qquad
 PR=\begin{pmatrix}2\ii&0&1\\0&-1&0\\1&0&0\end{pmatrix}.
\end{equation*}
Direct calculation gives the following.

\begin{lemma}\label{lem:parabolic-types}
The element $RA^{-1}RA$ is regular unipotent and fixes $p_2$. The elements
$PR$ and $(PR)^2$ are screw-parabolic and fix $p_1$.
\end{lemma}

\section{Construction of the Ford domain of $\Gamma$}\label{sec:ford}

In this section, we prove Theorem \ref{thm:fordmain}.

\subsection{The principal spheres}

\begin{figure}[htbp]
\centering
\tikzset{every picture/.style={line width=0.75pt}}
\begin{tikzpicture}[x=0.6pt,y=0.6pt,yscale=-1,xscale=1]

\draw  [line width=1.5]  (152.34,222.37) .. controls (152.34,192.82) and (181.95,168.86) .. (218.48,168.86) .. controls (255.01,168.86) and (284.62,192.82) .. (284.62,222.37) .. controls (284.62,251.92) and (255.01,275.87) .. (218.48,275.87) .. controls (181.95,275.87) and (152.34,251.92) .. (152.34,222.37) -- cycle ;
\draw  [line width=1.5]  (284.62,219.62) .. controls (284.62,190.07) and (314.23,166.12) .. (350.76,166.12) .. controls (387.29,166.12) and (416.9,190.07) .. (416.9,219.62) .. controls (416.9,249.17) and (387.29,273.13) .. (350.76,273.13) .. controls (314.23,273.13) and (284.62,249.17) .. (284.62,219.62) -- cycle ;
\draw  [line width=1.5]  (418.59,219.62) .. controls (418.59,190.07) and (448.21,166.12) .. (484.73,166.12) .. controls (521.26,166.12) and (550.87,190.07) .. (550.87,219.62) .. controls (550.87,249.17) and (521.26,273.13) .. (484.73,273.13) .. controls (448.21,273.13) and (418.59,249.17) .. (418.59,219.62) -- cycle ;
\draw  [line width=1.5]  (148.95,115.36) .. controls (148.95,85.81) and (178.56,61.85) .. (215.09,61.85) .. controls (251.62,61.85) and (281.23,85.81) .. (281.23,115.36) .. controls (281.23,144.91) and (251.62,168.86) .. (215.09,168.86) .. controls (178.56,168.86) and (148.95,144.91) .. (148.95,115.36) -- cycle ;
\draw  [line width=1.5]  (281.23,112.61) .. controls (281.23,83.06) and (310.84,59.11) .. (347.37,59.11) .. controls (383.9,59.11) and (413.51,83.06) .. (413.51,112.61) .. controls (413.51,142.16) and (383.9,166.12) .. (347.37,166.12) .. controls (310.84,166.12) and (281.23,142.16) .. (281.23,112.61) -- cycle ;
\draw  [line width=1.5]  (415.2,112.61) .. controls (415.2,83.06) and (444.81,59.11) .. (481.34,59.11) .. controls (517.87,59.11) and (547.48,83.06) .. (547.48,112.61) .. controls (547.48,142.16) and (517.87,166.12) .. (481.34,166.12) .. controls (444.81,166.12) and (415.2,142.16) .. (415.2,112.61) -- cycle ;
\draw  [line width=1.5]  (157.43,436.39) .. controls (157.43,406.84) and (187.04,382.88) .. (223.57,382.88) .. controls (260.1,382.88) and (289.71,406.84) .. (289.71,436.39) .. controls (289.71,465.94) and (260.1,489.89) .. (223.57,489.89) .. controls (187.04,489.89) and (157.43,465.94) .. (157.43,436.39) -- cycle ;
\draw  [line width=1.5]  (289.71,433.64) .. controls (289.71,404.09) and (319.32,380.14) .. (355.85,380.14) .. controls (392.37,380.14) and (421.99,404.09) .. (421.99,433.64) .. controls (421.99,463.19) and (392.37,487.15) .. (355.85,487.15) .. controls (319.32,487.15) and (289.71,463.19) .. (289.71,433.64) -- cycle ;
\draw  [line width=1.5]  (423.68,433.64) .. controls (423.68,404.09) and (453.29,380.14) .. (489.82,380.14) .. controls (526.35,380.14) and (555.96,404.09) .. (555.96,433.64) .. controls (555.96,463.19) and (526.35,487.15) .. (489.82,487.15) .. controls (453.29,487.15) and (423.68,463.19) .. (423.68,433.64) -- cycle ;
\draw  [line width=1.5]  (154.04,329.38) .. controls (154.04,299.83) and (183.65,275.87) .. (220.18,275.87) .. controls (256.7,275.87) and (286.32,299.83) .. (286.32,329.38) .. controls (286.32,358.93) and (256.7,382.88) .. (220.18,382.88) .. controls (183.65,382.88) and (154.04,358.93) .. (154.04,329.38) -- cycle ;
\draw  [line width=1.5]  (286.32,326.63) .. controls (286.32,297.08) and (315.93,273.13) .. (352.46,273.13) .. controls (388.98,273.13) and (418.59,297.08) .. (418.59,326.63) .. controls (418.59,356.18) and (388.98,380.14) .. (352.46,380.14) .. controls (315.93,380.14) and (286.32,356.18) .. (286.32,326.63) -- cycle ;
\draw  [line width=1.5]  (420.29,326.63) .. controls (420.29,297.08) and (449.9,273.13) .. (486.43,273.13) .. controls (522.96,273.13) and (552.57,297.08) .. (552.57,326.63) .. controls (552.57,356.18) and (522.96,380.14) .. (486.43,380.14) .. controls (449.9,380.14) and (420.29,356.18) .. (420.29,326.63) -- cycle ;
\draw [line width=2.25]  [dash pattern={on 2.53pt off 3.02pt}]  (74,280) -- (116.73,281.36) ;
\draw [line width=2.25]  [dash pattern={on 2.53pt off 3.02pt}]  (547.57,271.55) -- (589,272) ;
\draw [line width=2.25]  [dash pattern={on 2.53pt off 3.02pt}]  (349,6) -- (349.06,44.02) ;
\draw [line width=2.25]  [dash pattern={on 2.53pt off 3.02pt}]  (361.02,503.98) -- (362,536) ;

\draw (332,209.4) node [anchor=north west][inner sep=0.75pt]    {$\mathcal{I}( R)$};
\draw (179,211.4) node [anchor=north west][inner sep=0.75pt]    {$A^{-1}(\mathcal{I}( R))$};
\draw (463.8,207.02) node [anchor=north west][inner sep=0.75pt]    {$A(\mathcal{I}( R))$};
\draw (318,103.4) node [anchor=north west][inner sep=0.75pt]    {$P(\mathcal{I}( R))$};
\draw (444,102.4) node [anchor=north west][inner sep=0.75pt]    {$PA(\mathcal{I}( R))$};
\draw (171,98.4) node [anchor=north west][inner sep=0.75pt]    {$PA^{-1}(\mathcal{I}( R))$};
\draw (164,320.4) node [anchor=north west][inner sep=0.75pt]    {$P^{-1} A^{-1}(\mathcal{I}( R))$};
\draw (322,323.4) node [anchor=north west][inner sep=0.75pt]    {$P^{-1}(\mathcal{I}( R))$};
\draw (441,323.4) node [anchor=north west][inner sep=0.75pt]    {$P^{-1} A(\mathcal{I}( R))$};

\end{tikzpicture}
\caption{A schematic view of the Ford domain of $\Gamma$.}
\label{fig:I-R-orbit}
\end{figure}
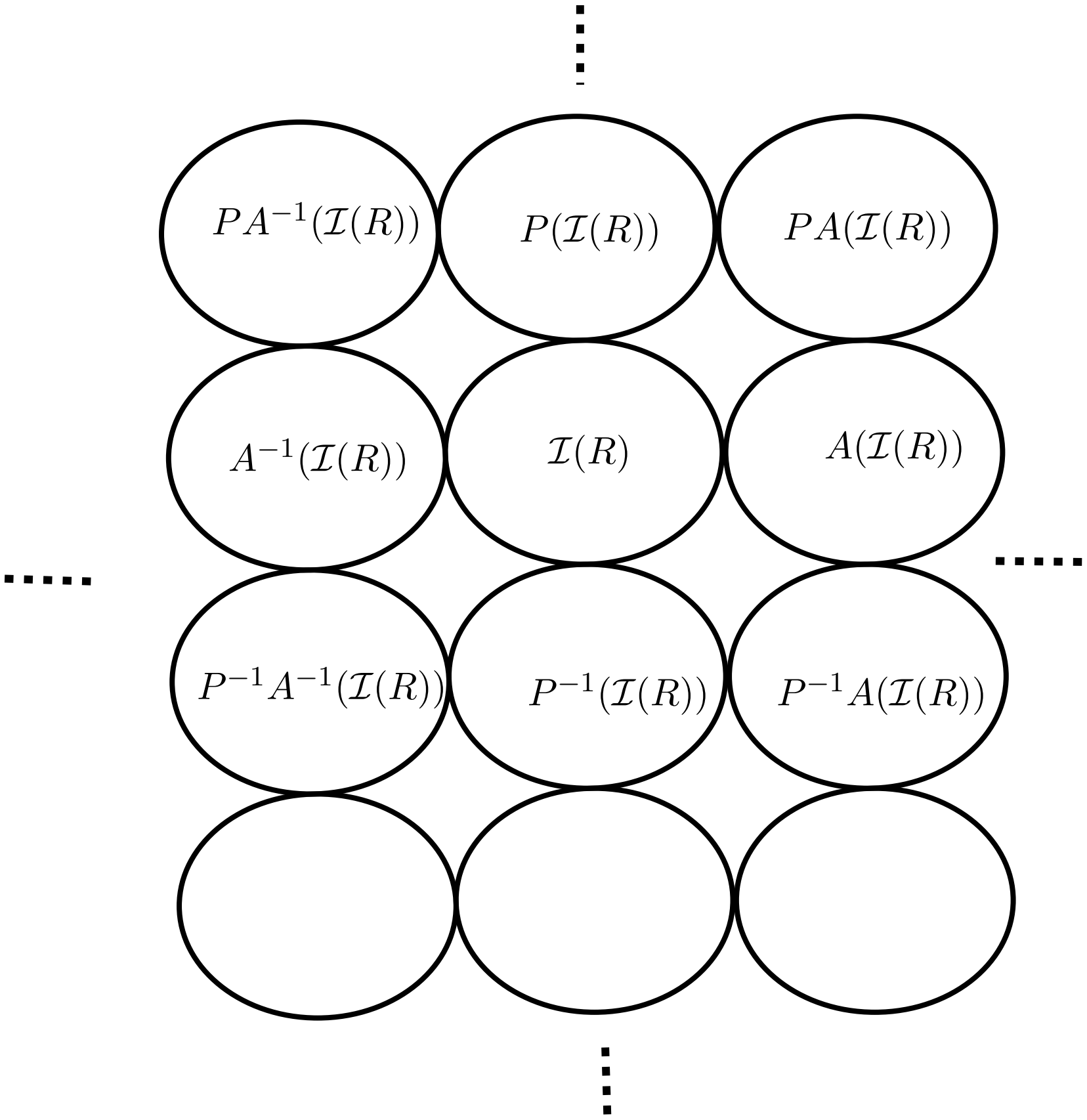

The isometric sphere $\I(R)$ is centered at $(0,0)$ and has Cygan radius
$\sqrt2$. We describe all its $H$-translates directly. See Figure~\ref{fig:I-R-orbit}.

\begin{definition}\label{def:principal-spheres}
For $m,n\in\ZZ$, let
\[
 \I_{m,n}=\I(P^nA^mRA^{-m}P^{-n})=P^nA^m\bigl(\I(R)\bigr).
\]
Let $B_{m,n}$ be the closed Cygan ball in $\HH\cup\partial\HH$ bounded by $\I_{m,n}$, including its ideal boundary. Then $B_{m,n}$ is a 4-ball, $\I_{m,n}$ is a 3-ball, and $B_{m,n}\cap\partial\HH$ is a 3-ball; moreover,
\[
\partial B_{m,n}=\I_{m,n}\cup (B_{m,n}\cap\HH).
\]
We call $\I_{m,n}$, $B_{m,n}$, and $B_{m,n}\cap\partial\HH$ the \emph{principal sphere}, \emph{principal ball}, and \emph{principal boundary ball}, respectively.
\end{definition}

The reader may wonder why $\I_{m,n}$, which is a 3-ball, is called a principal sphere. This is because $\I_{m,n}$ is an isometric sphere.

The equality in this definition follows from
\eqref{eq:sphere-transformations}. Since $P^nA^m$ is a Heisenberg
translation, $\I_{m,n}$ has center $(2\sqrt2m,4n) \in \mathbb{C}\times \mathbb{R}$ and radius
$\sqrt2$. Its ball is
\begin{equation}\label{eq:balls}
 B_{m,n}=\left\{(z,t,u):
 \begin{aligned}
 &(|z-2\sqrt2m|^2+u)^2\\
 &\quad +(t-4n+4\sqrt2m\operatorname{Im}z)^2\le4,\quad u\ge0
 \end{aligned}\right\}.
\end{equation}
Write $\mathcal F$ for their common closed exterior, as
in~\eqref{eq:mainford}. We will verify that this region satisfies the conditions of the Poincar\'e  polyhedron theorem.

\subsection{Disjointness and tangencies}

\begin{lemma}\label{lem:packing}
The principal balls are pairwise disjoint in $\HH$. Their only
intersections lie on the boundary $\partial\HH$ and are the points
\[
\begin{aligned}
 B_{m,n}\cap B_{m+1,n}&=\{((2m+1)\sqrt2,4n)\},\\
 B_{m,n}\cap B_{m,n+1}&=\{(2\sqrt2m,4n+2)\},
\end{aligned}
\]
written in Heisenberg coordinates on $\partial\HH\setminus\{q_\infty\}$.
Each intersection is a tangency, and there are no triple contacts.
The family is locally finite away from $q_\infty$.
\end{lemma}

\begin{proof}
By $H$-invariance of $\mathcal F$, it suffices to compare $B_{0,0}$ with $B_{m,n}$
for $(m,n)\ne(0,0)$. For any point $(z,t,u)$ in the intersection $B_{0,0} \cap B_{m,n}$, we have $|z|\le \sqrt2$ and $|z-2\sqrt2m|\le\sqrt2$, hence
\begin{equation}
 2\sqrt2|m|\le |z|+|z-2\sqrt2m|\le2\sqrt2.
 \label{eq:ineq-z-m}
\end{equation}
If $m\ne0$, equality forces $m=\pm1$ and $z=m\sqrt2$.
The two ball inequalities then give $u=t=0$ and $n=0$.
If $m=0$, they give $|t|\le2$ and $|t-4n|\le2$;
since $n\ne0$, necessarily $n=\pm1$, $t=2n$ and $z=u=0$.
Conversely, each of these four points satisfies both ball equations.
At the horizontal contacts the spinal spheres have common tangent
plane $x=\pm\sqrt2$, and at the vertical contacts it is $t=\pm2$.
Thus the spheres are tangent there. Translating gives the displayed
formulas. The four contacts on each ball are distinct, excluding
triple intersections.

On a compact set of finite coordinates,
$|z-2\sqrt2m|\le\sqrt2$ bounds $m$, and the second term
of~\eqref{eq:balls} then bounds $n$. This proves local finiteness.
\end{proof}

\subsection{Side pairings and the Poincar\'e polyhedron theorem}
We apply the Poincar\'e polyhedron theorem to the Ford domain
$\mathcal F$ modulo its symmetry group $H$. By Lemma~\ref{lem:packing},
each principal sphere contributes a whole side. These sides are the
isometric spheres $s_h=h\I(R)\cap\HH$, indexed by $h\in H$. Define
their side-pairing maps by
\[
 \sigma(s_h)=hRh^{-1}.
\]
The translation periods of $H$ are imposed only after constructing the
$H$-invariant polyhedron; the corresponding sides are not part of this
list of isometric-sphere sides.

\begin{proposition}\label{prop:side-pairings}
The maps $\sigma$ are side pairings of $\mathcal F$  compatible with $H$. For every
$h\in H$, writing $S=\sigma(s_h)$, one has
\begin{equation}\label{eq:side-pairing-intersection}
 S(s_h)=s_h,\qquad S^2=1,\qquad
 \mathcal F\cap S^{-1}\mathcal F=s_h,\qquad
 \mathcal F^\circ\cap S^{-1}\mathcal F^\circ=\varnothing.
\end{equation}
Moreover, $\mathcal F\cup S^{-1}\mathcal F$ contains a neighborhood of every point
of $s_h$ in $\HH$.
\end{proposition}
\begin{proof}
The map $S$ is an involution preserving $s_h$ and exchanging the two
sides of its ball. Since $\mathcal F$ is outside that ball, $S\mathcal F$ is inside
it. Their intersection is therefore contained in $s_h$.
Conversely, Lemma~\ref{lem:packing} gives $s_h\subset\mathcal F$, and
$S(s_h)=s_h$ gives the equality in~\eqref{eq:side-pairing-intersection}.

Let $p\in s_h$. Both $p$ and $Sp$ have neighborhoods disjoint from
all other principal balls, by separation and local finiteness.
Choose a neighborhood $U$ of $p$ so that $U$ and $S(U)$ have this
property. The part of $U$ outside the ball of $s_h$ belongs to $\mathcal F$,
and its part inside the ball belongs to $S^{-1}\mathcal F$. This proves
local tiling. Finally,
\[
 \sigma(ks_h)=k\sigma(s_h)k^{-1}\qquad(k,h\in H),
\]
so the pairings are compatible with $H$. No nonidentity element of
$H$ preserves a principal side, since it would preserve its center.
\end{proof}

\subsection{Parabolic cycles and completeness}

The ideal contacts of the balls $B_{k,l}$ are exactly
\begin{equation}\label{eq:all-contact-points}
 \bigl((2m+1)\sqrt2,4n\bigr),\qquad
 \bigl(2\sqrt2m,4n+2\bigr),\qquad m,n\in\ZZ.
\end{equation}
They form two $H$-orbits, represented by $p_2$ and $p_1$.
The horizontal point in~\eqref{eq:all-contact-points} is fixed by
$$(P^nA^{m+1})RA^{-1}RA(P^nA^{m+1})^{-1},$$ and the vertical point is fixed by
$$(P^nA^m)PR(P^nA^m)^{-1}.$$

\begin{proposition}\label{prop:ideal-cycles}
The horizontal and vertical contacts form distinct $\Gamma$-orbits.
Their side-pairing cycles give
\[
 \Stab_\Gamma(p_2)=\langle R,A^{-1}RA\rangle,
 \qquad \Stab_\Gamma(p_1)=\langle PR\rangle.
\]
The parabolic return maps are $RA^{-1}RA$ and $PR$.
\end{proposition}
\begin{proof}
At $p_2$, the two incident sides are paired by $R$ and $A^{-1}RA$,
which both fix $p_2$. For the vertical contacts the cycle is
\[
 p_1\xrightarrow{\ R\ }p_3\xrightarrow{\ P\ }p_1.
\]
To see that these cycles exhaust the stabilizers, follow a reduced
word from right to left, starting at a contact. If an intermediate
translation places the point outside $B_{0,0}$ and off its boundary,
the next $R$ sends it into the strict interior of $B_{0,0}$.
Every remaining internal translation and reflection then keeps it
strictly inside some principal ball, so it cannot end at a contact.
Consequently, just before each $R$, the point must be one of
$p_0,p_1,p_2,p_3$.

The only translations between these four points are the identity,
$A^{\pm1}$ between $p_2,p_0$, and $P^{\pm1}$ between $p_3,p_1$.
The map $R$ fixes $p_0,p_2$ and exchanges $p_1,p_3$.
Thus the two types cannot mix. Every horizontal loop based at $p_2$
is generated by $R$ and $A^{-1}RA$, whereas every vertical loop
based at $p_1$ is a power of $PR$.
Their return maps are parabolic by Lemma~\ref{lem:parabolic-types},
so they preserve horospheres at their fixed points.
\end{proof}

Recall the closed translation period $\mathcal T$ of $H$ in $\mathbb{C}\times\mathbb{R}$, defined in \eqref{eq:def-T}.

\begin{proposition}\label{prop:poincare-conditions}
The polyhedron $\mathcal F$, its symmetry group $H$, and the maps $\sigma$
satisfy the hypotheses of the Poincar\'e polyhedron theorem for coset
decompositions. Consequently, $\mathcal F$ is the Ford domain of
$\Gamma$ based at $q_\infty$, and $\mathcal F\cap\mathcal T$ is a
fundamental domain for $\Gamma$. The resulting presentation is
\[
 \Gamma=\langle A,P,R\mid [A,P]=1,\ R^2=1\rangle
       \cong\ZZ^2*(\ZZ/2).
\]
Moreover, $\Stab_\Gamma(q_\infty)=H$. The subgroup
$$\Gamma_0=\langle A,P,RAR,RPR\rangle$$ is the kernel of the
character $\Gamma\to\ZZ/2$ sending $A,P$ to $0$ and $R$ to $1$;
it is isomorphic to $\ZZ^2*\ZZ^2$. Its contact
stabilizers are
\[
 \Stab_{\Gamma_0}(p_2)=\langle RA^{-1}RA\rangle,
 \qquad \Stab_{\Gamma_0}(p_1)=\langle(PR)^2\rangle.
\]
\end{proposition}
\begin{proof}
The principal spheres are pairwise disjoint in $\HH$, so $\mathcal F$
has one $H$-orbit of sides and no interior edges or vertices. It is
connected, since increasing $u$ keeps a point outside every ball and
$u>2$ lies in $\mathcal F^\circ$. Proposition~\ref{prop:side-pairings}
verifies the side-pairing, compatibility, and local tiling conditions;
there are no interior ridge cycles to check.

The ideal contacts are the points in~\eqref{eq:all-contact-points}.
By Proposition~\ref{prop:ideal-cycles}, their return maps $RA^{-1}RA$
and $PR$ are parabolic, hence preserve horoballs centered at their
fixed points. The incident involutions at $p_2$ preserve these
horoballs as well, so transporting a chosen horoball along each
side-pairing orbit gives a consistent system of horoballs and verifies
completeness at the ideal contacts.

The coset theorem \cite[Theorem~5.1]{PW} therefore applies. The
symmetry relations give $[A,P]=1$, and compatibility reduces every
side pairing to a conjugate of $R$, with $R^2=1$. Since there are no
interior ridges, there are no further cycle relations. The theorem also
gives the tessellation by $\Gamma/H$ and the fundamental region
$\mathcal F\cap\mathcal T$. As the bounding sides are the isometric
spheres of their pairing maps, $\mathcal F$ is the Ford domain based
at $q_\infty$. With Lemma~\ref{lem:packing}, this proves
Theorem~\ref{thm:fordmain}.

To determine the infinity stabilizer, apply a reduced word to
$q_\infty$. The first occurrence of $R$ sends it to $(0,0)$, strictly
inside $B_{0,0}$; every subsequent nontrivial internal translation
moves it to a different principal ball, and the next $R$ sends it back
inside $B_{0,0}$. Hence every reduced word containing $R$ takes
$q_\infty$ to a finite point, so $\Stab_\Gamma(q_\infty)=H$.

The presentation defines the stated character; its kernel is generated
by $H$ and $RHR$, and reduction in the free product gives
$$\Gamma_0=H*(RHR)\cong\ZZ^2*\ZZ^2.$$ Intersecting the stabilizers in
Proposition~\ref{prop:ideal-cycles} with the parity kernel finally
gives $\langle RA^{-1}RA\rangle$ at $p_2$ and $\langle(PR)^2\rangle$
at $p_1$.
\end{proof}



\begin{figure}[htbp]
\centering
\includegraphics[width=.66\textwidth]{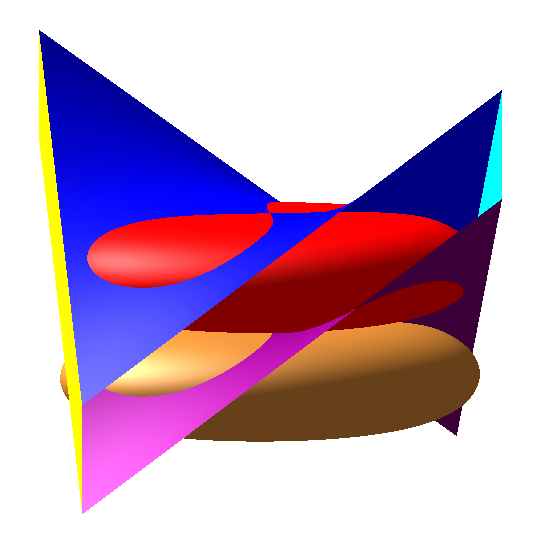}
\caption{The period $\mathcal T$ of the action of $H$ on $\mathbb{C} \times \mathbb{R}$.}
\label{fig:periodT}
\end{figure}

\begin{remark}\label{rem:changingperiod}
The construction gives a fundamental domain $\mathcal F \cap \mathcal T$ for the orbifold group
$\Gamma$ acting on $\Omega$. 
There is one $H$-orbit of  sides, although a chosen translation
period can meet several representatives. However, in the period
$\mathcal T$, the spheres meeting $\partial \HH$ are precisely
$\I(R)$, $P\I(R)$, and $P^{-1}\I(R)$. Indeed, the horizontal projections
exclude $m\ne0$ except at ideal contacts. On $B_{0,n}$,
\[
 |t+2xy-4n|\le |t-4n|+2|xy|
       \le\sqrt{4-(x^2+y^2+u)^2}+x^2+y^2
       \le2\sqrt2,
\]
which excludes $|n|\ge2$. The two adjacent vertical translates enter
the period near the vertical contacts. This subdivision by translation
sides does not change the number of side orbits. In Figure~\ref{fig:periodT}, the region bounded by the cyan, blue, yellow and purple surfaces is the period domain $\mathcal{T}$. The red and gold spheres are the spinal spheres of $R$ and $PRP^{-1}$, respectively. We do not draw the spinal sphere of   $P^{-1}RP$. The intersections of the period domain $\mathcal{T}$ with the spinal spheres of $R$, $PRP^{-1}$, and $P^{-1}RP$ are too complicated for the study of $\Omega(\Gamma)/\Gamma_0$. As in Section~\ref{sec:comparison}, we will choose another period domain for the $H$-action on $\mathbb{C} \times \mathbb{R}$.
\end{remark}

\section{Topology of the manifold at infinity of $\Gamma_0$}\label{sec:topology}


We prove Theorem~\ref{thm:main} in this section. We first describe the ideal boundary of a fundamental domain for $\Gamma$.
Cutting this region and reassembling its corner pieces yields four square-pyramid $3$-balls with explicit face pairings.
Only then do we use $[\Gamma:\Gamma_0]=2$: adjoining the four $R$-images and gluing corresponding bases gives four octahedral $3$-balls. Their remaining face pairings identify the $3$-manifold at infinity of $\Gamma_0$ with the link complement $S^3\setminus \texttt{L12n2256}$.


\subsection{A simple model $\mathcal{R}$ for the $H$-action on $\mathcal{F}_{\infty}$}\label{sec:comparison} 
\begin{figure}[htbp]
\centering
\includegraphics[width=.66\textwidth]{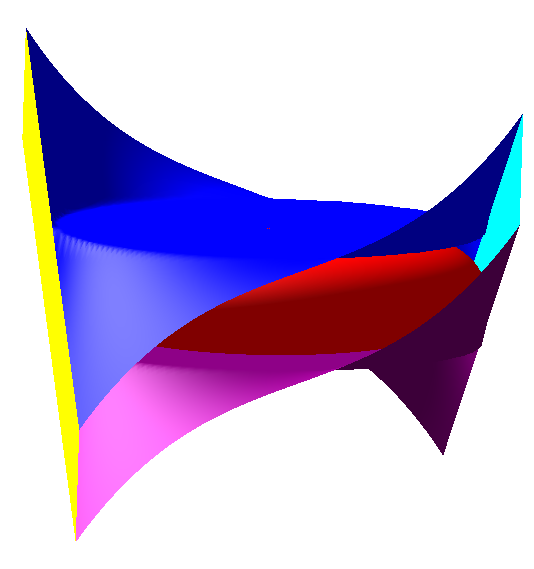}
\caption{The period $\mathcal T_*$ of the action of $H$ on $\mathbb{C} \times \mathbb{R}$.}
\label{fig:periodTstar}
\end{figure}

This is the key technical part of the proof of Theorem~\ref{thm:main}. Denote by $$B=B_{0,0}\cap \partial \HH,$$ which is a 3-ball in $\mathbb{C} \times \mathbb{R}$. We first construct a fundamental domain $\mathcal{T}_*\!\setminus B$ of the $H$-action on $\mathcal{F}_{\infty}$, which is simple in the topological sense, but complicated in the geometric sense, due to the Cygan metric on the Heisenberg group, so a fundamental domain is usually twisted. Then we make an explicit homeomorphism from $\mathcal{T}_*\!\setminus B$ to a subset $\mathcal{R}$ of $\mathbb{R}^3$, $\mathcal{R}$ is also simple in the geometric sense. The reader may compare Figure~\ref{fig:periodTstar} with the left part of Figure~\ref{fig:prism-cuts-3d}.

Let $\Omega=\Omega(\Gamma)$ be domain of discontinuity of $\Gamma$, and let $\mathcal F_\infty= \mathcal F \cap \partial \HH$ be the ideal
part of the Ford domain $\mathcal F$. The side-pairing tessellation of $\mathcal F$ extends to the ideal boundary away from $q_\infty$ and the $H$-translates of $p_0,p_1,p_2,p_3$, all of which are parabolic fixed points. Removing these
points gives $\mathcal F_\infty\cap\Omega$, a fundamental region for
the action of $\Gamma$ modulo $H$; its boundary identifications are
induced by $H$ and the principal sphere pairings.  Note that since $\Gamma_0$ is an index-two subgroup of $\Gamma$, we have $\Omega(\Gamma)=\Omega(\Gamma_0)$; hence $\Omega/\Gamma_0$ is a double cover of $\Omega/\Gamma$.

By Remark~\ref{rem:changingperiod}, the period $\mathcal T$ of $H$ is
not well suited to studying the $3$-manifold $M=\Omega/\Gamma_0$; we
therefore choose another period $\mathcal T_*$ of $H$ in
$\mathbb{C}\times\mathbb{R}$. We then construct the cuts of $\mathcal{T}_*\!\setminus B$ directly in
Heisenberg coordinates. The period sides and the cutting surfaces are
given by piecewise formulas, and their boundary traces respect the
original maps $A,P,R$. This follows the direct-cutting approach of
Ma--Xie~\cite[Sections~5.2--5.3]{Magic}. All the pieces below are
topological polyhedra with curved faces.

Set $a=\sqrt2$ for this construction. On $|x|\le a$ define
\begin{equation}
\label{eq:def-b}
b(x,y)=
\begin{cases}
0, & x^2+y^2\le 2,\\[4pt]
\displaystyle\frac{2x(x^2+y^2-2)}{y}, & x^2+y^2\ge 2.
\end{cases}
\end{equation}
The function $b$ is well-defined: for $x^2+y^2>2$ we have $y\ne0$,
so the denominator does not vanish, and at $x^2+y^2=2$ both branches
give $0$.

We set
\begin{equation}
  \mathcal{T}_* = \{(x+y\ii, t) \in \mathbb{C} \times \mathbb{R} : |x|\le a,\ |t+b(x,y)|\le 2\},
  \label{eq:def-Tstar}
\end{equation}
which should be compared with \eqref{eq:def-T}. The reader may compare Figures~\ref{fig:periodTstar} and~\ref{fig:periodT}. The main difference is that we flatten the blue surface near the red sphere so that the two have only one tangent point, instead of intersecting in a figure-eight curve. By $P$-symmetry, we flatten the purple surface accordingly.
Also set
\begin{equation*}
  \mathcal D=\mathcal F_\infty\cap\mathcal T_*.
\end{equation*}
By Lemma \ref{lem:direct-period} bellow, $\mathcal D=\mathcal T_*\setminus\operatorname{int}B$.

We now consider four surfaces in $\mathbb{C} \times \mathbb{R}$, whose union is the boundary of $\mathcal{T}_*$.

The surface $F_1$ (the cyan parallelogram in Figure \ref{fig:periodTstar}) is the infinite strip in the plane
$x=-\sqrt{2}$  by
\[-2+2\sqrt{2}\,y\le t\le 2+2\sqrt{2}\,y.
\]
Its boundary consists of the two parallel lines
$t=-2+2\sqrt{2}\,y$ and $t=2+2\sqrt{2}\,y$.

The surface $F_2$ (the yellow parallelogram in Figure \ref{fig:periodTstar}) is the infinite strip in the plane
$x=\sqrt{2}$  by
\[
  -2-2\sqrt{2}\,y\le t\le 2-2\sqrt{2}\,y.
\]
Its boundary consists of the two parallel lines
$t=-2-2\sqrt{2}\,y$ and $t=2-2\sqrt{2}\,y$.

The surface $F_3$ (the purple subsurface in Figure \ref{fig:periodTstar}) is the graph of
$t=2-b(x,y)$ over the strip $-\sqrt{2}\le x\le\sqrt{2}$ and $y \in \mathbb{R}$. Its boundary
consists of the following pieces.
\begin{itemize}
  \item Left edge:
  \[
    x=-\sqrt{2},\quad t=2+2\sqrt{2}\,y.
  \]
  \item Right edge:
  \[
    x=\sqrt{2},\quad t=2-2\sqrt{2}\,y.
  \]
\end{itemize}

The surface $F_4$ (the blue subsurface in Figure \ref{fig:periodTstar}) is the graph of $t=-2-b(x,y)$ over the
strip $-\sqrt{2}\le x\le\sqrt{2}$  and $y \in \mathbb{R}$. Its boundary consists of the following pieces.
\begin{itemize}
  \item Left edge:
  \[
    x=-\sqrt{2},\qquad t=-2+2\sqrt{2}\,y .
  \]
  \item Right edge:
  \[
    x=\sqrt{2},\qquad t=-2-2\sqrt{2}\,y .
  \]
\end{itemize}

We are now ready to see that the $F_i$ are infinite strips embedded in
$\mathbb{C}\times\mathbb{R}$ with disjoint interiors, and that they are glued
together along their boundaries into an infinite annulus, which is exactly the
boundary of $\mathcal{T}_*$.


Lemma~\ref{lem:direct-period} implies that the period $\mathcal{T}_*$ is better suited to the study of the $3$-manifold $M=\Omega/\Gamma_0$.

\begin{lemma}\label{lem:direct-period}
The $H$-translates of $\mathcal{T}_*$ cover the Heisenberg group
$\mathbb{C}\times\mathbb{R}$ with disjoint interiors. The opposite
sides of $\mathcal{T}_*$, namely $F_1$ and $F_2$, and $F_3$ and $F_4$,
are paired by $A$ and $P$, respectively. Moreover, $\mathcal{T}_*$
contains the entire principal spinal sphere $B=\{|z|^4+t^2\le4\}$,
and no other spinal sphere meets the interior of $\mathcal{T}_*$. The
principal sphere meets the sides exactly at $p_0,p_1,p_2,p_3$.
\end{lemma}
\begin{proof}
The function $b$ is continuous. At a seam with $y\to0$, the
second branch satisfies $|b(x,y)|\le2a|y|$.
Moreover $b(\pm a,y)=\pm2ay$. Since 
\[
  A(x+\ii y,t)=(x+2a+\ii y,\ t-4ay),
\]
for $q=(-\sqrt{2}+\ii y,t)\in F_1$ with $-2+2\sqrt{2}\,y\le t\le 2+2\sqrt{2}\,y$ we have
\[
  A(q)=(\sqrt{2}+\ii y,\ t-4\sqrt{2}\,y)=(\sqrt{2}+\ii y,\ t_1),
\]
where
\[
  -2-2\sqrt{2}\,y\le t_1\le 2-2\sqrt{2}\,y,
\]
that is, $A(q)\in F_2$. We are now ready to see that
$A\colon F_1\to F_2$ is a homeomorphism.
Since
\[
  P(x+\ii y,t)=(x+\ii y,\ t+4),
\]
for $q=(x+\ii y,\,-2-b(x,y))\in F_4$ with $-\sqrt{2}\le x\le\sqrt{2}$ we have
\[
  P(q)=(x+\ii y,\ t+4)=(x+\ii y,\ t_1),
\]
where $t_1=2-b(x,y)$. Hence $P(q)\in F_3$, that is, $P(F_4)\subset F_3$.
We are now ready to see that $P\colon F_4\to F_3$ is a homeomorphism.

It is easy to see that for any $(x+ \ii y, t) \in \mathbb{C} \times \mathbb{R}$, there is $(m,n)$ such that $A^mP^n(x+ \ii y, t) \in \mathcal T_*$. We now assume
\[
  q=(x+\ii y,t)=(x_1+2ma+\ii y_1,\ t_1-4ma y_1+4n)\in\mathcal{T}_*\cap A^mP^n\mathcal{T}_*,
\]
where $(x_1+\ii y_1,t_1)$ also lies in $\mathcal{T}_*$.
Since $x,x_1\in[-\sqrt{2},\sqrt{2}]$, we have $m\in\{0,1,-1\}$.
If $m=0$, then $$(x_1+\ii y_1,t_1)=(x+\ii y,t+4n).$$
Since $|t+4n+b(x,y)|\le2$ and $|t+b(x,y)|\le2$, we must have $n=0$.
If $m=1$, then $x=\sqrt{2}$ and $x_1=-\sqrt{2}$, and
\[
  (\sqrt{2}+\ii y,t)=(\sqrt{2}+\ii y_1,\ t_1-4ay_1+4n)\in\mathcal{T}_*\cap AP^n\mathcal{T}_*;
\]
then $y_1=y$, $(x+\ii y,t)\in F_2$ and $(x_1+\ii y_1,t_1)\in F_1$. Thus
\begin{align}
  -2-2\sqrt{2}\,y &\le t=t_1-4ay+4n\le 2-2\sqrt{2}\,y \label{eq:t-range}
\end{align}
and
\begin{align}
  -2+2\sqrt{2}\,y &\le t_1\le 2+2\sqrt{2}\,y.  \label{eq:t1-range}
\end{align}
Equation \eqref{eq:t1-range} is equivalent to
\begin{align}
  -2-2\sqrt{2}\,y &\le t_1-4ay\le 2-2\sqrt{2}\,y. \label{eq:t1-4ay-range}
\end{align}
Equations \eqref{eq:t-range} and \eqref{eq:t1-4ay-range} imply $n\in\{0,\pm1\}$.
The case $m=-1$ is similar.
Thus the $H$-translates of $\mathcal{T}_*$ cover the Heisenberg group
$\mathbb{C}\times\mathbb{R}$ with disjoint interiors, so $\mathcal{T}_*$
is a fundamental region for $H$.

On the $3$-ball $B$, we have $|z|\le a$ and $b=0$, so $B\subset
\mathcal{T}_*$. For $m\ne0$, the projection of $A^mP^nB$ to the
$(x,y)$-plane misses the strip $-a<x<a$; it can touch the strip only
at $x=\pm a$, $y=0$, for $m=\pm1$. For $m=0$ and $n\ne0$, the
projection of the disk satisfies $b=0$, and the translated height
interval misses $(-2,2)$. The equality cases give exactly the four
contacts. The same equalities show that $B$ meets no other point of a
periodic side.
\end{proof}


Since $\Omega/\Gamma$ is a quotient space of $\mathcal T_*\setminus\operatorname{int}B$, we now cut $\mathcal T_*\setminus\operatorname{int}B$ into $3$-polytopes.
We use a single family of curves to describe the cuts and their faces; to this end, we parametrize \(\mathcal{T}_{*}\setminus\operatorname{int}B\); see Lemma~\ref{lem:direct-fibres}.

Let
\begin{equation}\label{eq:E-rectangle}
  E=[-a,a]\times[-2,2].
\end{equation}
and let $c$ and $h$ be the functions
\[
\begin{aligned}
  c(v)&=(4-v^2)^{1/4},\\
  h(\xi,v)&=\sqrt{\max\{0,\ c(v)^2-\xi^2\}}.
\end{aligned}
\]

For $(\xi,v)\in E$ and $|\eta|\ge h(\xi,v)$ put
$$r=\sqrt{\xi^2+\eta^2}.$$ For $0<r\le a$ and $v\ne0$, define
\begin{equation}
\label{eq:def-k}
  k(r,v)=\frac{(2-r^2)(4-v^2)^{1/2}}{r^2v},
\end{equation}
and
\begin{equation}
\label{eq:def-omega}
  \omega(r,v)=\frac{1-\ii k(r,v)}{\sqrt{1+k(r,v)^2}}.
\end{equation}
We can extend \(k(r,v)\) and \(\omega(r,v)\) so that \(k(a,0)=0\) and \(\omega(a,0)=1\). We will prove the continuity of \(k(r,v)\) and \(\omega(r,v)\) for \(r\le a\) using \eqref{eq:slope-bound}.

Take
\[
  \mathcal{R}=\{(\xi,v,\eta):\ (\xi,v)\in E,\ |\eta| \geq h(\xi,v)\}\subset E\times\mathbb{R}.
\]
Since $h(\xi,v)=0$ when $(\xi,v)\in E$ lies in the interior of the disk $E_c$
bounded by the curve $$\xi^4+v^2=4,$$ and $h(\xi,v)>0$ when $(\xi,v)$
lies outside $E_c$, see the left part of Figure~\ref{fig:boundarycuts}.
It follows that $\mathcal{R}$ is the complement in $E\times\mathbb{R}$
of the interior of the topological $3$-ball
\[
B_{\mathcal R}=\{(\xi,v,\eta): \eta^2+\xi^2\leq (4-v^2)^{1/2}\}.
\]
Even though the boundary of the $3$-ball $B_{\mathcal R}$
is not a geometric sphere, it is tangent to the boundary of
$E\times\mathbb{R}$ at four points; see the left part of
Figure~\ref{fig:prism-cuts-3d}. So $\mathcal{R}$ is a convenient model of
$\mathcal{T}_*\setminus\operatorname{int}B$, and we will illustrate this fact.

We take the function
\[
  \gamma\colon \mathcal{R}\to\mathcal{T}_*\setminus\operatorname{int}B
\]
given by
\begin{equation}\label{eq:direct-fibres}
  \gamma_{\xi,v}(\eta)=
  \begin{cases}
    (\omega(r,v)(\xi+\ii\eta),\ v), & r\le a,\\[3pt]
    (\xi+\ii\eta,\ v-b(\xi,\eta)), & r\ge a,
  \end{cases}
\end{equation}
for each $(\xi,v) \in E$. 
From  \eqref{eq:def-b}, \eqref{eq:def-k} and \eqref{eq:def-omega},  the branches of $\gamma_{\xi,v}$ agree at $r=a$. At $(r,v)=(0,\pm2)$, the horizontal
coordinate in the definition of $\gamma_{\xi,v}$ is defined to be zero.
These are direct parametrizations of curves in the original period domain; the
parameter plane $E$ is used to specify their base disks and their incidence relations.



\begin{lemma}\label{lem:direct-fibres}
The map
\[
  \gamma\colon \mathcal{R}\to\mathcal{T}_*\setminus\operatorname{int}B
\]
is a homeomorphism, and as $|\eta|\to\infty$ it tends uniformly
to $q_\infty$. For simplicity, we denote by $R$, $A$, and $P$ the
conjugated maps $\gamma^{-1}R\gamma$, $\gamma^{-1}A\gamma$, and
$\gamma^{-1}P\gamma$ acting on $\mathcal{R}$. We also denote by
$F_1,\dots,F_4$ and $\partial B$ their preimages under $\gamma$
in $\mathcal{R}$.
\begin{itemize}
  \item
  On the period sides $F_1,\dots,F_4$, $A$ and $P$ preserve $\eta$
  and identify the corresponding opposite sides of $E$.
  \item
    On the principal spinal sphere $\partial B$, $R$ has the parameter
  correspondence
  \begin{equation}\label{eq:direct-R-marking}
    R\bigl(\xi,v,\pm h(\xi,v)\bigr)
    =\bigl(\xi,-v,\pm h(\xi,-v)\bigr),
    \qquad \xi^4+v^2\le4.
  \end{equation}
  
\end{itemize}

\end{lemma}
\begin{proof}



The parameter inequality defining $\mathcal R$ is equivalent to
\begin{equation}\label{eq:r4v2}
r^4+v^2=(\xi^2+\eta^2)^2+v^2\ge 4.
\end{equation}
For $r\le a$ and $v\notin\{0,\pm2\}$,  we have $r\ge c(v)$ by \eqref{eq:r4v2}, and $(2-r^2)/r^2$
decreases with $r$. Then
\[
|k(r,v)|
=\left|\frac{(2-r^2)c(v)^2}{r^2v}\right|
=\frac{(2-r^2)c(v)^2}{r^2|v|}
\le \frac{2-c(v)^2}{|v|}
=\frac{|v|}{2+c(v)^2}
\]
thus one has
\begin{equation}\label{eq:slope-bound}
|k(r,v)|\le\frac{|v|}{2+c(v)^2}.
\end{equation}
The cases $v=0,\pm2$ follow from the stated
limiting values. This gives continuity at $v=0$, where necessarily
$r=a$. At $r=0$, $v=\pm2$, continuity follows from the horizontal
modulus as $r\to0$. At $r=a$, $k=0$ and $b=0$.

In the first branch of $\gamma_{\xi,v}$, that is, for
$(\xi,\eta,v)\in\mathcal R$ satisfying
$r=(\xi^2+\eta^2)^{1/2}\le a$, we write
$\gamma_{\xi,v}(\eta)=(x+\ii y,v)$. By \eqref{eq:def-omega},
\[
x^2+y^2=\xi^2+\eta^2\le2.
\]
So we have $|x|\le a$ and $|v+b(x,y)|=|v|\le2$, since, by
\eqref{eq:def-b}, $b(x,y)=0$ in this case. That is,
$\gamma_{\xi,v}(\eta)\in\mathcal T_*$. Moreover, by \eqref{eq:r4v2},
\[
(x^2+y^2)^2+v^2=(\xi^2+\eta^2)^2+v^2\ge4,
\]
so $(x+\ii y,v)\notin\operatorname{int}B$. In summary,
$\gamma_{\xi,v}(\eta)\in\mathcal T_*\setminus\operatorname{int}B$.

In the second branch of $\gamma_{\xi,v}$, that is, for
$(\xi,\eta,v)\in\mathcal R$ satisfying
$r=(\xi^2+\eta^2)^{1/2}\ge a$, we write
$\gamma_{\xi,v}(\eta)=(x+\ii y,t)$; then
\[
x=\xi,\qquad y=\eta,\qquad t=v-b(x,y).
\]
So, by \eqref{eq:E-rectangle}, we have $|x|\le a$ and
$|t+b(x,y)|=|v|\le2$. That is,
$\gamma_{\xi,v}(\eta)\in\mathcal T_*$. Moreover,
\[
(x^2+y^2)^2+t^2
=(\xi^2+\eta^2)^2+\bigl(v-b(\xi,\eta)\bigr)^2
\ge(\xi^2+\eta^2)^2\ge4,
\]
so $(x+\ii y,t)\notin\operatorname{int}B$. Thus,
$\gamma_{\xi,v}(\eta)\in\mathcal T_*\setminus\operatorname{int}B$.

In summary, $\gamma$ is a continuous map from $\mathcal{R}$ to
$\mathcal{T}_*\setminus\operatorname{int}B$.

Consider the four sides of $E\times\mathbb{R}$:
\begin{itemize}
  \item $F_{\mathcal R1}$ is the infinite strip in the plane $\xi=-a$;
  \item $F_{\mathcal R2}$ is the infinite strip in the plane $\xi=a$;
  \item $F_{\mathcal R3}$ is the infinite strip in the plane $v=2$;
    \item $F_{\mathcal R4}$ is the infinite strip in the plane $v=-2$.
\end{itemize}

For $(-a,v,\eta)\in F_{\mathcal R1}$,
\[
\gamma(-a,v,\eta)=(x+\ii y,t)=(-a+\ii\eta,\ v-b(-a,\eta)),
\]
which lies in the side $F_1$ of $\mathcal T_*$. Moreover, the induced
map
\[
(v,\eta)\mapsto(v,\ v-b(-a,\eta))
\]
is a homeomorphism from $[-2,2]\times\mathbb{R}$ to
$[-2,2]\times\mathbb{R}$ by \eqref{eq:def-b}. In turn,
$\gamma\colon F_{\mathcal R1}\to F_1$ is a homeomorphism. Similarly,
$\gamma\colon F_{\mathcal R2}\to F_2$ is a homeomorphism.

For $(\xi,2,\eta)\in F_{\mathcal R3}$,
\[
\gamma(\xi,2,\eta)=(x+\ii y,t)=(\xi+\ii\eta,\ 2-b(\xi,\eta)),
\]
which lies in the side $F_3$ of $\mathcal T_*$. The induced map
\[
(\xi,\eta)\mapsto(\xi+\ii\eta,\ 2-b(\xi,\eta))
\]
is a homeomorphism from $F_{\mathcal R3}$ to $F_3$. Similarly,
$\gamma\colon F_{\mathcal R4}\to F_4$ is a homeomorphism.

For $(\xi,v,\eta)\in\partial B_{\mathcal R}$, we have
\[
\gamma(\xi,v,\eta)=(x+\ii y,t)=(\omega(r,v)(\xi+\ii\eta),\ v),
\]
and
\[
(x^2+y^2)^2+t^2=(\xi^2+\eta^2)^2+v^2=4,
\]
so $\gamma(\xi,v,\eta)\in\partial B\subset\mathcal T_*$. For fixed
$v\in[-2,2]$, the map
\[
\xi+\ii\eta \mapsto x+\ii y=\omega(r,v)(\xi+\ii\eta)
\]
is a homeomorphism from a circle to a circle, since, for fixed $v$,
$\omega(r,v)$ is a complex constant. Thus $\gamma$ is a
homeomorphism from $\partial B_{\mathcal R}$ to $\partial B$.


If  $\gamma_{\xi,v}(\eta)=\gamma_{\xi_1,v_1}(\eta_1)$, then we have $$r=\sqrt{\xi^2+\eta^2}=\sqrt{\xi^2_1+\eta^2_1}.$$
If $r\leq a$, we have $v=v_1$, and in this case $\omega(r,v)$ is a
rotation depending only on $r$ and $v$; we have
$(\xi,\eta)=(\xi_1,\eta_1)$.
If $r\geq a$, we have $(\xi,\eta)=(\xi_1,\eta_1)$; then
$v-b(\xi,\eta)=v_1-b(\xi,\eta)$ implies $v=v_1$.
In summary, $\gamma$ is injective.


We take  the  map
\[
\beta\colon \mathcal{T}_{*}\setminus\operatorname{int}B
\longrightarrow \mathcal{R}
\]
given by
\begin{equation}
\label{eq:inverse-fibres}
\beta(x+\ii y,t)=
\begin{cases}
\displaystyle
\left(
\frac{\operatorname{Re}\!\bigl(\omega(\rho,t)^{-1}(x+\ii y)\bigr)}{\rho},
\;
t,
\;
\frac{\operatorname{Im}\!\bigl(\omega(\rho,t)^{-1}(x+\ii y)\bigr)}{\rho}
\right),
& \rho\le a,
\\[12pt]
\displaystyle
\bigl(x,\,
t+b(x,y),\,
y\bigr),
& \rho\ge a,
\end{cases}
\end{equation}
where
\[
\rho=\sqrt{x^{2}+t^{2}},
\]
and
\[
\omega(\rho,t)^{-1}
=
\frac{1+\mathrm i\,k(\rho,t)}{\sqrt{1+k(\rho,t)^{2}}}.
\]
Then, by a similar argument as for $\gamma$, $\beta$ is a well-defined continuous function. Moreover, $\gamma\circ\beta$ is the identity map on $\mathcal{T}_{*}\setminus\operatorname{int}B$, and $\beta\circ\gamma$ is the identity map on $\mathcal{R}$. Hence $\gamma$ is a homeomorphism.



Thus  the curves defined by \eqref{eq:direct-fibres} give a continuous one-to-one
parametrization of $\mathcal{T}_*\setminus\operatorname{int}B$ by
$(\xi,v,\eta)$ with $(\xi,v)\in E$ and $|\eta|\ge h(\xi,v)$. At $\xi=\pm a$ the curves are
$(\pm a+\ii\eta,v\mp2a\eta)$, so $A$ preserves $\eta,v$.
At $v=\pm2$, the first branch has $k=0$ whenever $r>0$;
the second branch has height $\pm2-b$. Thus $P$ preserves
$\xi,\eta$ on these sides.

On the sphere $\partial B$, $r^4+v^2=4$ gives $k=v/(2+r^2)$.
Writing $\alpha(v)=\arcsin(v/2)$, the first branch is
$$(e^{-\ii\alpha(v)/2}(\xi+\ii\eta),v)$$ there.
The original side map on that sphere is
$(z,t)\mapsto(e^{\ii\alpha(t)}z,-t)$, proving
\eqref{eq:direct-R-marking}, including the poles by continuity.
\end{proof}

\subsection{Cutting the ideal boundary into four pyramids}\label{subsec:boundaryballs}
We divide $\mathcal{T}_{*}\setminus\operatorname{int}B$ into polytopes via the homeomorphism $\gamma$, and then reassemble its corner pieces to obtain four square-pyramid $3$-balls.

\begin{figure}[htbp]
\centering
\includegraphics[width=.96\textwidth]{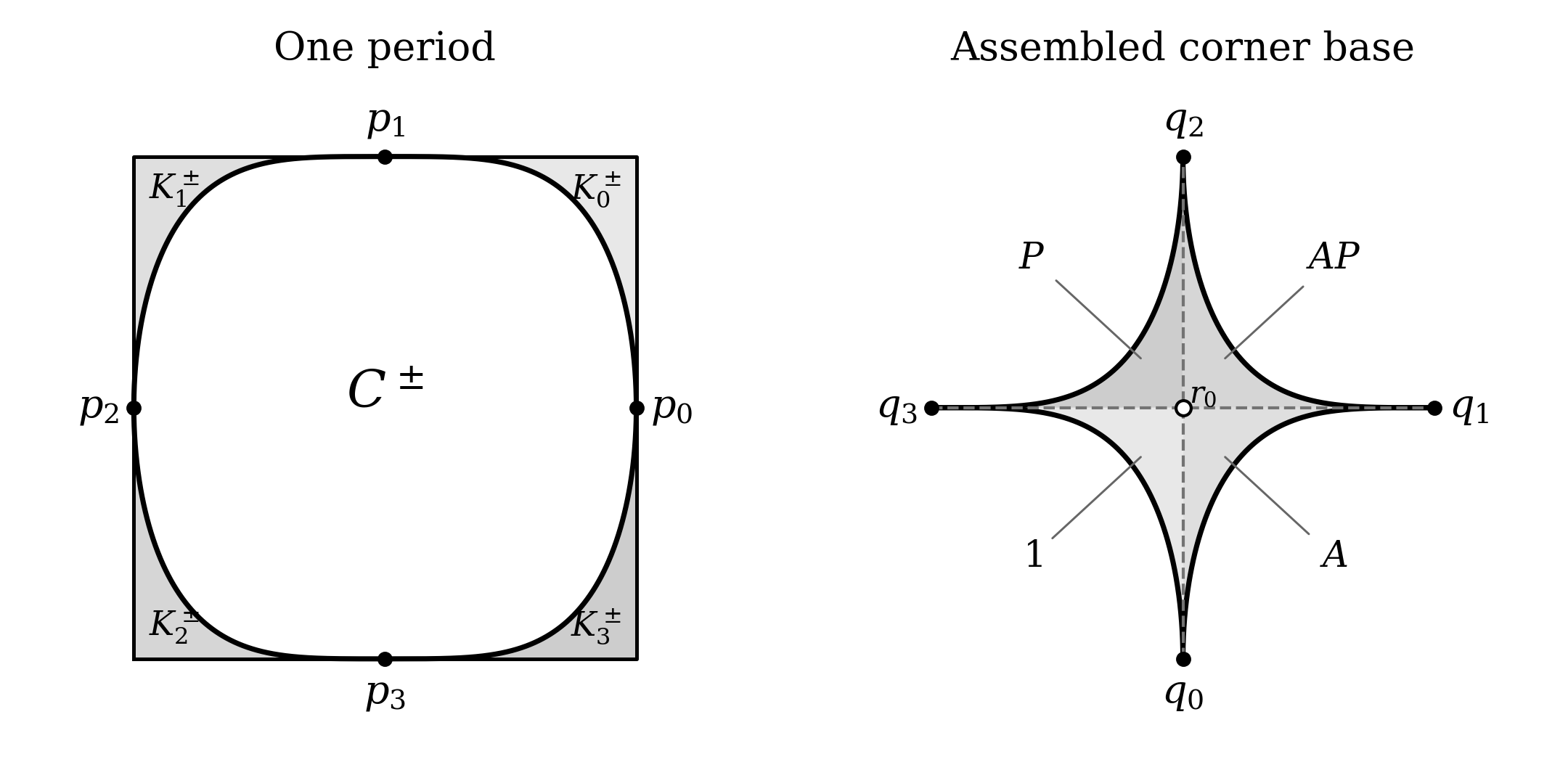}
\caption{The parameter disks for the direct cuts. Left: the oval
$\xi^4+v^2=4$ bounds the central disk; its four arcs are extended
by~\eqref{eq:direct-side-disks}. Right: translating the four
corner disks by $1,A,AP,P$ gives one square disk. Dashed seams
and the open central point are internal subdivisions. These
are diagrams of the parameters, not projections of the curved
surfaces in Heisenberg group.}
\label{fig:boundarycuts}
\end{figure}

Divide the disk $E$ in \eqref{eq:E-rectangle} into the central disk
\[
 E_{\rm c}=\{(\xi,v):\xi^4+v^2\le4\}
\]
and the four closed corner disks $E_k$ for $k=0,1,2,3$, indexed counterclockwise from the upper-right corner. Write $e_k$ for the common arc of
$E_k$ and $E_{\rm c}$. Its endpoints have parameters
$$(a,0),\quad (0,2), \quad (-a,0), \quad (0,-2)$$ in that cyclic order, representing points 
$p_0,p_1,p_2,p_3$ in $\mathcal T_*$, see the left part of Figure~\ref{fig:boundarycuts}. The ordinary corners of $E$ are
\[
 r_0=(a,2),\quad r_1=(-a,2),\quad
 r_2=(-a,-2),\quad r_3=(a,-2)
\]
in the original Heisenberg coordinates; their imaginary parts
are zero.

\begin{figure}[htbp]
\centering
\includegraphics[width=\textwidth]{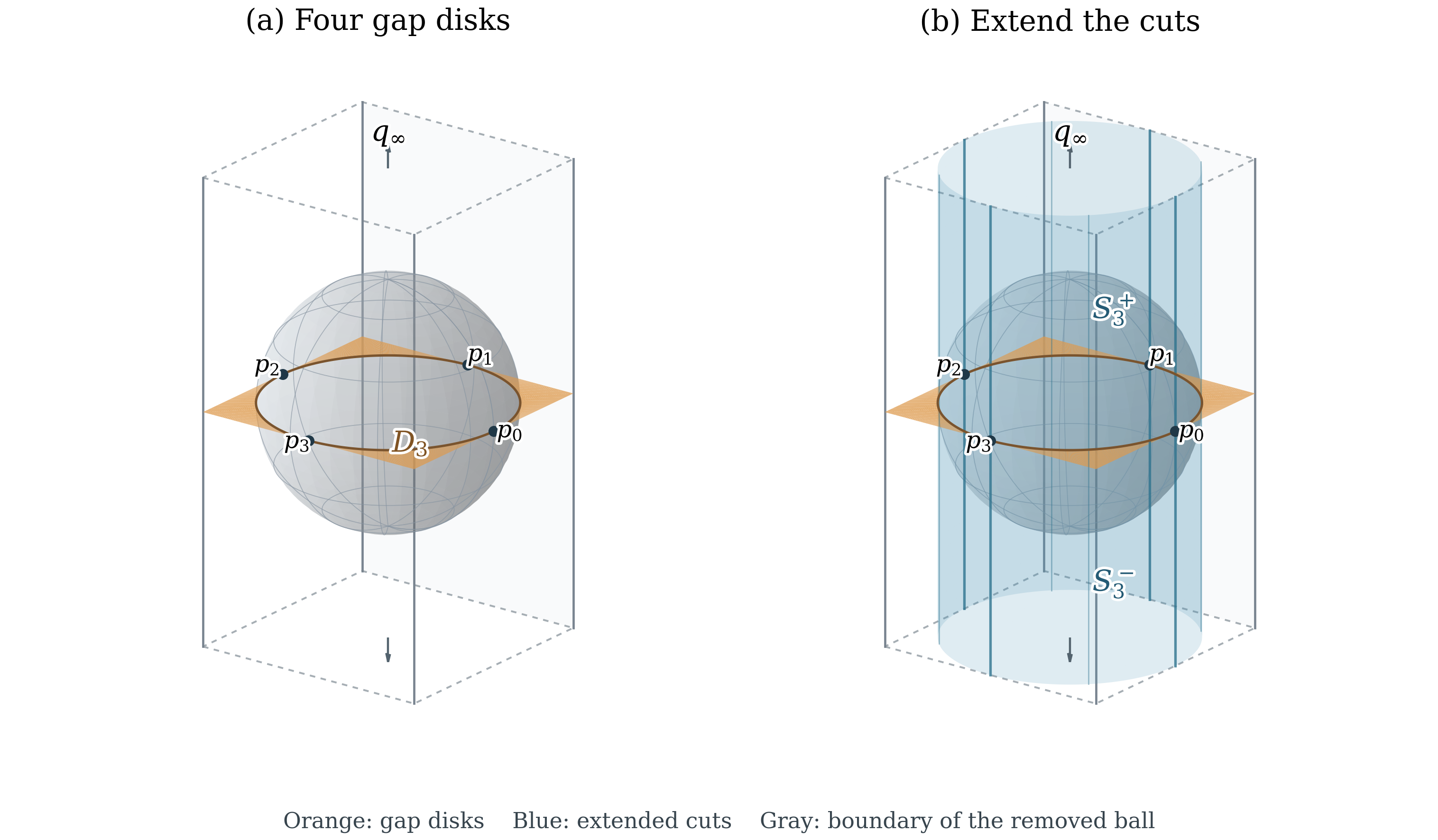}
\caption{A schematic prism with a ball removed. Left: the four
gap disks meet the ball along its equator. Right: extending the
four equatorial arcs in both directions gives the eight cutting
faces. The round ball represents the principal Cygan ball, and
the cylinders represent~\eqref{eq:cut-patches}; this is a
topological schematic, not a drawing in Heisenberg coordinates.
The finite viewing window adds no end faces.}
\label{fig:prism-cuts-3d}
\end{figure}

The first four cutting disks of $\gamma(\mathcal R)=\mathcal{T}_{*}\setminus\operatorname{int}B$ are explicitly given by
\begin{equation*}
 D_k=\{\gamma_{\xi,v}(0):(\xi,v)\in E_k\}.
\end{equation*}
It suffices to write the upper-right disk, since
\begin{equation*}
 E_0:\quad (\xi,v) \in [-a,a] \times [2,2],\quad \xi^4+v^2 \geq 4,\quad \xi \geq 0,\ v \geq 0.
\end{equation*}
By the definition of $D_0$, $r=\sqrt{\xi^2+0^2}=\xi \leq a$; thus we obtain the first branch of $\gamma_{\xi,v}$ in \eqref{eq:direct-fibres}:
\begin{equation*}
 D_0:\quad (z,t)=(r\omega(r,s),s) \in \mathbb{C} \times \mathbb{R},
 \quad 0\le s\le2,\quad c(s)\le r\le a,
\end{equation*}
where $s=v$ and $r=\xi$.
The edge $r=c(s)$ joins $p_0$ to $p_1$ on the principal sphere.
The edges $r=a$ and $s=2$ are straight side segments meeting at
$r_0=(a,2)$. At $s=0$ the interval collapses to $p_0$, and
$(r,s)=(0,2)$ represents $p_1$. The disks $D_1,D_2,D_3$ are
the respective images of $D_0$ under
\[
 (z,t)\mapsto(-z,t),\qquad
 (z,t)\mapsto(-\overline z,-t),\qquad
 (z,t)\mapsto(\overline z,-t).
\]
On the principal
sphere their union $\cup^3_{i=0} D_i$ has trace
\[
 (2+|z|^2)\operatorname{Im}z+t\operatorname{Re}z=0.
\]
By Lemma~\ref{lem:direct-fibres}, the four disks are embedded, their interiors are disjoint and avoid every ball $h(B)$ for $h\in H$, and their boundary traces agree under $A$, $P$, and $R$. Each $D_k$ is a curvilinear
triangle $(p_k,r_k,p_{k+1})$. Cutting along them gives the halves
$$\mathcal D^\pm \subset \mathcal{T}_{*}\setminus\operatorname{int}B$$ parametrized by $\pm\eta\ge h(\xi,v)$, see Figure \ref{fig:prism-cuts-3d}. 
The signs refer to $\eta$, which need not have the sign of
$\operatorname{Im}z$. Each cut is restored by the identity.
Ideal vertices are omitted from the actual domain and are
adjoined only when discussing the compactified balls.

Extend each spherical edge $e_k$ by the same curves to obtain surfaces
\begin{equation}\label{eq:direct-side-disks}
 S_k^\pm=\{\gamma_{\xi,v}(\eta) \in \mathbb{C} \times \mathbb{R}:
                (\xi,v)\in e_k,\ \pm\eta\ge0\}
\end{equation}
for $k=0,1,2,3$. Since for $(\xi, v) \in e_k$, $\xi^4 \leq 4$, here $\gamma_{\xi,v}(\eta)$ is given by using the first branch of~\eqref{eq:direct-fibres} for $|\eta|$ small and using the second branch of~\eqref{eq:direct-fibres} for $|\eta|$ large.
Each $S_k^\pm$ compactifies to a triangular disk $(q_\infty, p_k, p_{k+1})$.
The authors remark that each $S_k^\pm$ is geometrically complicated in $\mathcal{T}_{*}\setminus\operatorname{int}B$; however, the preimages of the $S_k^\pm$ are very simple in $\mathcal{R}$. The union of the sets $\gamma^{-1}(S_k^\pm)$ is an almost round annulus; see the right part of Figure~\ref{fig:prism-cuts-3d}.

Again we write only the upper-right face. Let $u$ be a signed
parameter: $u\ge0$ gives $S_0^+$ and $u\le0$ gives $S_0^-$.
For $0\le s\le2$, put
\[
 c=c(s),\qquad d=\sqrt{2-c^2},\qquad r=\sqrt{c^2+u^2}.
\]
The two patches have the single description
\begin{equation}\label{eq:cut-patches}
 (z,t)=
 \begin{cases}
 (\omega(r,s)(c+\ii u),s),&|u|\le d,\\[2pt]
 \bigl(c+\ii u,\ s-2c(u-d^2/u)\bigr),&|u|\ge d.
 \end{cases}
\end{equation}
The first patch lies in $|z|\le a$ and starts on the sphere;
the second lies in $|z|\ge a$ and extends to infinity.
At $|u|=d$ both give $(z,t)=(c+\ii u,s)$. This seam on
$|z|=a$ is part of the face interior, not a new polyhedral edge.
The values at $(s,u)=(0,0),(2,0)$ are $p_0,p_1$;
continuity follows from~\eqref{eq:slope-bound}.

The three edges of the compactified faces $S_0^+$ and $S_0^-$ are now explicit:
\begin{itemize}
\item $u=0$ is the arc
\[
 (z,t)=\left(c(s)e^{-\ii\arcsin(s/2)/2},s\right)
\]
from $p_0$ to $p_1$;
\item $s=0$ is $(z,t)=(a+\ii u,-2au)$, from $p_0$ to $q_\infty$;
\item $s=2$ is $(z,t)=(\ii u,2)$, from $p_1$ to $q_\infty$.
\end{itemize}
In the last two items take $u\ge0$ or $u\le0$ for the chosen halves $S_0^+$ and $S_0^-$, respectively. The end $|u|\to\infty$ is the single vertex $q_\infty$.
The remaining faces follow from the same coordinate symmetries:
\[
\renewcommand{\arraystretch}{1.3}
\begin{array}{c|c|c}
 k&\text{map applied to }(z,t)&\text{image of }S_0^\pm\\ \hline
 1&(-z,t)&S_1^\mp\\[0.3ex]
 2&(-\overline z,-t)&S_2^\pm\\[0.3ex]
 3&(\overline z,-t)&S_3^\mp
\end{array}
\]
The formulas follow from $k(r,-v)=-k(r,v)$ and
$$b(-x,y)=b(x,-y)=-b(x,y).$$
These symmetries describe the cuts; the actual side pairings
remain $A,P,R$. Figure~\ref{fig:prism-cuts-3d} illustrates the
incidence of the gap disks and the extended faces.

Cutting $\mathcal{D}^{\pm}$ along the union of four disks $\bigcup_{i=0}^{3} S^{\pm}_{i}$ gives the central piece $C^{\pm}$ over $E_{\mathrm{c}}$ and corner pieces $K_{k}^{\pm}$ over $E_{k}$ for $k=0,1,2,3$; see the right part of Figure~\ref{fig:prism-cuts-3d}. No displacement of the gap disks is needed.

\begin{lemma}\label{lem:direct-cones}
The piece $C^\pm$ is a square-pyramid ball. Its principal base is
$(p_0,p_1,p_2,p_3)$ and its apex is $q_\infty$.
Each $K_k^\pm$ is a tetrahedral ball; its base is
$(p_k,r_k,p_{k+1})$ and its apex is $q_\infty$.
Its three side faces are
\[
 (q_\infty,p_k,p_{k+1}),\quad
 (q_\infty,r_k,p_k),\quad(q_\infty,r_k,p_{k+1}).
\]
The first is a new cut and the other two lie on period sides.
\end{lemma}
\begin{proof}
Over any one of the five parameter disks, write
$$\eta=\pm(h(\xi,v)+u)$$ with $u\ge0$.
Lemma~\ref{lem:direct-fibres} gives a product with $[0,\infty)$.
Compactify it by replacing $u$ with $u/(1+u)$ and collapsing
the entire level at one to a point. Uniform convergence to
$q_\infty$ identifies this compactification with the actual
closure. It is the cone on the corresponding disk, hence a
three-ball. The central base is the indicated half of the
principal sphere; the corner bases are exactly $D_k$.
Their boundary arcs give the listed faces. The ordinary vertices
$r_k$ are retained.
\end{proof}

The side-pairings are, for each sign,
\[
\begin{aligned}
 (q_\infty,r_1,p_2)_{K_1^\pm}
   &\xrightarrow{A}(q_\infty,r_0,p_0)_{K_0^\pm},\\
 (q_\infty,r_2,p_2)_{K_2^\pm}
   &\xrightarrow{A}(q_\infty,r_3,p_0)_{K_3^\pm},\\
 (q_\infty,r_3,p_3)_{K_3^\pm}
   &\xrightarrow{P}(q_\infty,r_0,p_1)_{K_0^\pm},\\
 (q_\infty,r_2,p_3)_{K_2^\pm}
   &\xrightarrow{P}(q_\infty,r_1,p_1)_{K_1^\pm}.
\end{aligned}
\]
Leave $K_0^\pm$ in place and move $K_1^\pm,K_2^\pm,K_3^\pm$ by $A,AP,P$, respectively. The four pieces meet around the curve from $r_0$ to $q_\infty$ and form $G^\pm$, that is
\[
G^+=K^+_0 \cup AK^+_1 \cup AP K^+_2\cup PK^+_3
\]
and
\[
G^-=K^-_0 \cup A K^-_1\cup AP K^-_2\cup PK^-_3.
\]
Their base disks join around the ordinary point $r_0$ to a
single disk with boundary vertices
\begin{equation*}
 \begin{aligned}
 q_0&=p_0=(a,0),&q_1&=Ap_1=(2a,2),\\
 q_2&=APp_2=(a,4),&q_3&=Pp_3=(0,2).
 \end{aligned}
\end{equation*}
See the right part of Figure \ref{fig:boundarycuts}.
The internal curve and the four base triangles are subdivisions,
not additional edges and faces of $G^\pm$. In particular $r_0$
is an interior point of its base and is not deleted.

\begin{lemma}\label{lem:four-boundary-pyramids}
The cuts and assemblies give four ideal square-pyramid balls
$C^+,C^-,G^+,G^-$. Their complete face identifications are
\begin{equation}\label{eq:boundary-pyramid-pairings}
 \begin{aligned}
 (q_\infty,p_0,p_1)_{C^\pm}
   &\xrightarrow{1}(q_\infty,q_0,q_3)_{G^\pm},\\
 (q_\infty,p_1,p_2)_{C^\pm}
   &\xrightarrow{A}(q_\infty,q_1,q_0)_{G^\pm},\\
 (q_\infty,p_2,p_3)_{C^\pm}
   &\xrightarrow{AP}(q_\infty,q_2,q_1)_{G^\pm},\\
 (q_\infty,p_3,p_0)_{C^\pm}
   &\xrightarrow{P}(q_\infty,q_3,q_2)_{G^\pm},\\[3pt]
 (p_0,p_1,p_2,p_3)_{C^\pm}
   &\xrightarrow{R}(p_0,p_3,p_2,p_1)_{C^\pm},\\
 (q_0,q_1,q_2,q_3)_{G^+}
   &\xrightarrow{\mathrm{id}}(q_0,q_1,q_2,q_3)_{G^-}.
 \end{aligned}
\end{equation}
Their quotient is the original side-pairing quotient of
$\mathcal D$.
\end{lemma}
\begin{proof}
The translations preserve the fibre parameter on every side along
which the pieces are glued.
Hence the four corner products glue to the product over the assembled
base disk. Its compactification is again a cone, so $G^\pm$ is a
square-pyramid ball. The pieces meet only along the displayed side
faces, by the period tiling.

Originally each $S_k^\pm$ was paired to its other copy by the identity.
Moving the corner copies by $1,A,AP,P$ gives the first four lines,
including their maps on whole faces. On the central
base,~\eqref{eq:direct-R-marking} gives the fifth line. The two copies
of each $D_k$ were glued pointwise; applying the same translation to
both copies leaves this gluing pointwise, giving the last line. No
collar map is introduced. All original sides are used in the assembly,
and every new cut is restored.
\end{proof}

\subsection{The index-two domain and its four octahedra}\label{subsec:fourboundaryoctahedra}

We now pass from $\Gamma$ to $\Gamma_0$. Since
$\Gamma=\Gamma_0\sqcup\Gamma_0R$, the union
$\mathcal D\cup R(\mathcal D)$ is a fundamental region for
$\Gamma_0$. Indeed, every $\Gamma$-translate of $\mathcal D$ is
a $\Gamma_0$-translate of one of these two pieces, and their
interiors are disjoint. The two pieces meet along the principal
face, because $R$ exchanges its inside and outside.

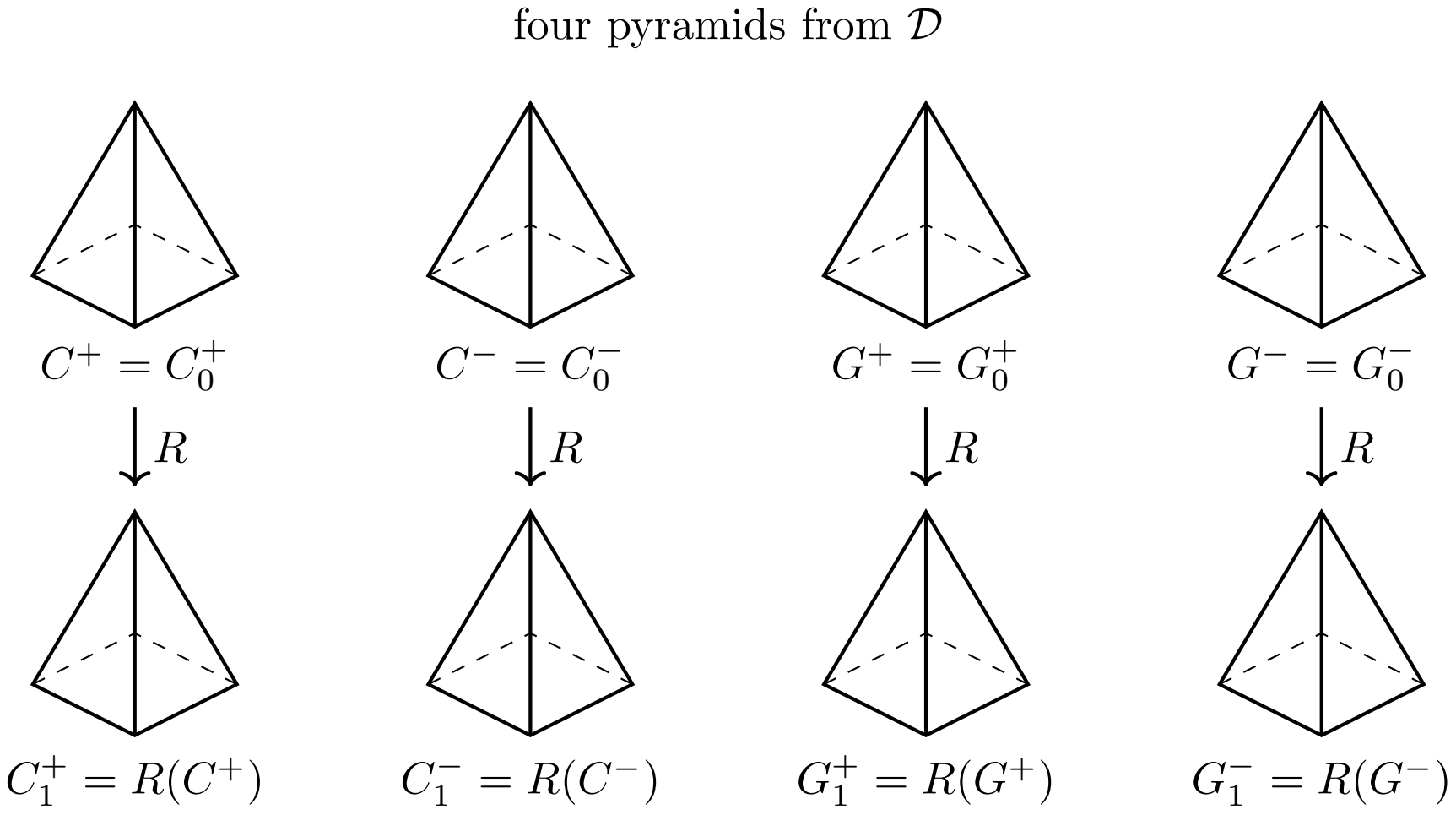
\begin{figure}[htbp]
\centering
\begin{tikzpicture}[x=1cm,y=1cm,font=\small]
 \foreach \dx/\name in {0/{C},3.1/{C},6.2/{G},9.3/{G}} {
  \begin{scope}[shift={(\dx,0)}]
   \foreach \dy in {0,-3.2} {
    \begin{scope}[shift={(0,\dy)}]
     \draw[dashed] (-.8,0)--(0,.4)--(.8,0) (0,.4)--(0,1.35);
     \draw[thick] (-.8,0)--(0,-.4)--(.8,0)--(0,1.35)--cycle;
     \draw[thick] (0,-.4)--(0,1.35);
    \end{scope}
   }
   \draw[->,thick] (0,-1.03)--(0,-1.65) node[midway,right] {$R$};
  \end{scope}
 }
 \foreach \dx/\labeltext in {0/{C^+=C_0^+},3.1/{C^-=C_0^-},6.2/{G^+=G_0^+},9.3/{G^-=G_0^-}} {
  \node at (\dx,-.7) {$\labeltext$};
 }
 \foreach \dx/\labeltext in {0/{C_1^+=R(C^+)},3.1/{C_1^-=R(C^-)},6.2/{G_1^+=R(G^+)},9.3/{G_1^-=R(G^-)}} {
  \node at (\dx,-3.95) {$\labeltext$};
 }
 \node[above] at (4.65,1.65) {four pyramids from $\mathcal D$};
\end{tikzpicture}
\caption{The four pyramids for $\Gamma$ and their $R$-images.
All faces and labels are transported by $R$. Pair the bases in
the two $C$ columns vertically, and pair the two $G$ bases within
each row. These four base gluings produce the four octahedral
balls in Figure~\ref{fig:fouroctahedra}.}
\label{fig:R-pyramids}
\end{figure}

Apply $R$ to the entire four-pyramid decomposition, including its
cuts, corner assemblies and markings. Let
\[
 C_s^\pm=R^s(C^\pm),\qquad G_s^\pm=R^s(G^\pm),\qquad s=0,1.
\]
The sign on an image denotes its originating half, not the sign
of its Heisenberg coordinate. In the $s$-th image, the local vertex
labels $q_\infty,p_k,q_k$ mean the actual points
$R^sq_\infty,R^sp_k,R^sq_k$, respectively. In particular the
apices of the original pyramids are at $q_\infty$, whereas those
of their $R$-images are at $Rq_\infty=(0,0)$; different vertex
occurrences are retained until the specified gluing identifies them.
Figure~\ref{fig:R-pyramids} records these eight pieces.

For a triangular face pairing $h\in\{1,A,AP,P\}$ in
$\mathcal D$, the corresponding pairing between its $R$-images
is $RhR\in\Gamma_0$. Thus the maps in the second copy $R(\mathcal D)$ are
$$1,\ RAR, \ RAPR, \ RPR.$$ Their ordered vertex correspondences are the
same when written in the local labels just defined.

On the common principal base, the gluing between the actual
regions $\mathcal D$ and $R(\mathcal D)$ is pointwise.
In local labels, a vertex $p_k$ in the first region is the same
point as $R(p_{-k})$ in the second. This accounts for the reversal
$k\mapsto-k$ in the first line below; it introduces no additional
$R$ side pairing in $\Gamma_0$. The gap bases retain the gluing
between the two cut halves, and its $R$-image in the second copy.
Since $\Gamma_0$ has finite index, $\Omega(\Gamma_0)=\Omega$.
Its torsion-free action is free and properly discontinuous, so the
resulting quotient is the manifold $M=\Omega/\Gamma_0$.

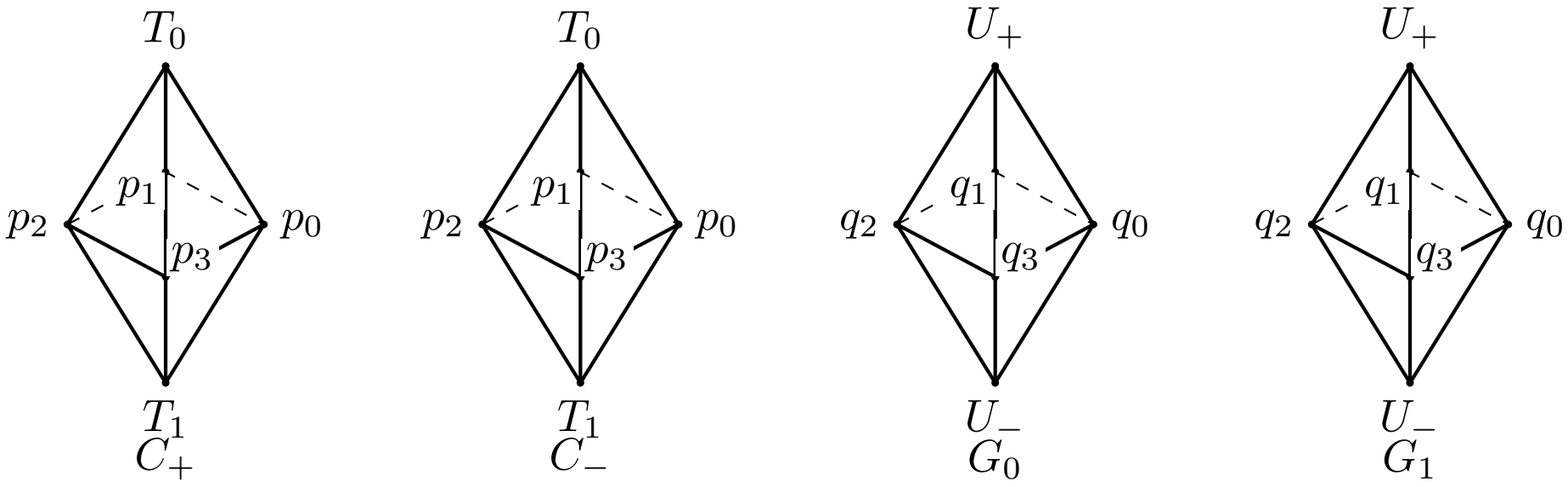
\begin{figure}[htbp]
\centering
\begin{tikzpicture}[x=.85cm,y=.85cm,font=\small]
 \foreach \dx/\name/\top/\bottom/\letter in
 {0/{C_+}/{T_0}/{T_1}/p,3.8/{C_-}/{T_0}/{T_1}/p,
  7.6/{G_0}/{U_+}/{U_-}/q,11.4/{G_1}/{U_+}/{U_-}/q} {
  \begin{scope}[shift={(\dx,0)}]
   \coordinate (u) at (0,1.45);
   \coordinate (d) at (0,-1.45);
   \coordinate (r) at (.9,0);
   \coordinate (b) at (0,.48);
   \coordinate (l) at (-.9,0);
   \coordinate (f) at (0,-.48);
   \draw[dashed] (l)--(b)--(r) (u)--(b)--(d);
   \draw[thick] (u)--(l)--(d)--(r)--cycle;
   \draw[thick] (l)--(f)--(r) (u)--(f)--(d);
   \foreach \p in {u,d,r,b,l,f} {\fill (\p) circle (.035);}
   \node[above] at (u) {$\top$};
   \node[below] at (d) {$\bottom$};
   \node[right] at (r) {$\letter_0$};
   \node[below left,fill=white,inner sep=1pt] at (b) {$\letter_1$};
   \node[left] at (l) {$\letter_2$};
   \node[above right,fill=white,inner sep=1pt] at (f) {$\letter_3$};
   \node at (0,-2.15) {$\name$};
  \end{scope}
 }
\end{tikzpicture}
\caption{The four octahedral balls obtained by pairing square
bases. Each label belongs to its own octahedron. The ordered
triangular face pairings are listed in
Table~\ref{tab:octahedral-pairings}. The marked ideal vertices are
removed when taking the manifold quotient.}
\label{fig:fouroctahedra}
\end{figure}

\begin{proposition}\label{prop:boundary-octahedra}
The four base identifications are as follows. In the first two lines the
vertex labels are local labels, while in the last two lines they are
the displayed labels.
\begin{equation*}
\begin{aligned}
 (p_0,p_1,p_2,p_3)_{C_0^+}
   &\xrightarrow{\mathrm{id}}(p_0,p_3,p_2,p_1)_{C_1^+},\\
   (p_0,p_1,p_2,p_3)_{C_0^-}
   &\xrightarrow{\mathrm{id}}(p_0,p_3,p_2,p_1)_{C_1^-},\\
 (q_0,q_1,q_2,q_3)_{G_0^+}
   &\xrightarrow{\mathrm{id}}(q_0,q_1,q_2,q_3)_{G_0^-},\\
 (q_0,q_1,q_2,q_3)_{G_1^+}
   &\xrightarrow{\mathrm{id}}(q_0,q_1,q_2,q_3)_{G_1^-}.
\end{aligned}
\end{equation*}
These identifications give the four octahedral balls shown in
Figure~\ref{fig:fouroctahedra}:
\[
 \begin{aligned}
 C_+&=C_0^+\cup C_1^+,&\qquad C_-&=C_0^-\cup C_1^-,\\
 G_0&=G_0^+\cup G_0^-,& G_1&=G_1^+\cup G_1^-.
 \end{aligned}
\]
Their sixteen triangular face pairings are listed in
Table~\ref{tab:octahedral-pairings}. The quotient, with all vertices
deleted, is homeomorphic to $M$.
\end{proposition}

\begin{proof}
Each base is a square disk. Gluing two three-balls along these
disks gives a three-ball. Its boundary consists of eight triangles,
with four equatorial vertices and two cone vertices, so it has
the boundary complex of an octahedron.

In $C_\pm$, call the two cone vertices $T_0,T_1$, and
use $p_0,p_1,p_2,p_3$ for the equatorial labels coming from
$C_0^\pm$. Since $R(p_k)=p_{-k}$, the vertex locally
labelled $p_k$ in $C_1^\pm$ has global label $p_{-k}$.
In $G_s$, call the upper and lower cone vertices $U_+,U_-$ and
use the common equatorial labels $q_k$.
Equation~\eqref{eq:boundary-pyramid-pairings} becomes
\begin{equation*}
 (T_s,p_{(-1)^s k},p_{(-1)^s(k+1)})_{C_\pm}
 \xrightarrow{R^s hR^s}
 (U_\pm,q_k,q_{k-1})_{G_s},
 \quad s=0,1,\quad k\in\ZZ/4.
\end{equation*}
Here $h=1,A,AP,P$ for $k=0,1,2,3$, respectively. These are precisely
the sixteen face pairs in the table, and their ordered triples also
specify all edge identifications. There is compatibility along the
whole edges, not just at their endpoints. On cone edges the side maps
preserve $|\eta|$, so we use $|\eta|/(1+|\eta|)$ as the interval
parameter. On a base edge we use $|v|/2$ on its local quarter arc
$e_k$, increasing from its horizontal contact to its vertical contact.
Translations transport this parameter, the gap gluing is pointwise,
and $R$ acts by $(\xi,v)\mapsto(\xi,-v)$, so $R$ also preserves
$|v|/2$. The parameter identifications around every edge cycle are
therefore identities.

Thus no nontrivial map of an edge is omitted from the table. After
fixing these edge parametrizations, extend a face chart across each
paired triangular disk, using its actual pairing to choose the chart on
the partner. The resulting boundary charts
extend over the balls. This identifies the marked topological quotient
with the affine face-gluing quotient.


Every operation used to obtain the four balls is a cut followed
by its recorded gluing or an assembly along an original side
pairing. Lemmas~\ref{lem:direct-fibres} and~\ref{lem:four-boundary-pyramids}
verify the principal marking and the pointwise gap identification.
The boundary identifications in Section~\ref{sec:comparison} therefore
identify the complete side-pairing quotient with $M$.
\end{proof}

\begin{table}[htbp]
\centering\small
\begin{tabular}{@{}ccl@{}}
\toprule
$s$&$k$&Ordered triangular face pairing\\
\midrule
0&0&$(T_0,p_0,p_1)_{C_\pm}\xrightarrow{1}
                  (U_\pm,q_0,q_3)_{G_0}$\\[3pt]
0&1&$(T_0,p_1,p_2)_{C_\pm}\xrightarrow{A}
                  (U_\pm,q_1,q_0)_{G_0}$\\[3pt]
0&2&$(T_0,p_2,p_3)_{C_\pm}\xrightarrow{AP}
                  (U_\pm,q_2,q_1)_{G_0}$\\[3pt]
0&3&$(T_0,p_3,p_0)_{C_\pm}\xrightarrow{P}
                  (U_\pm,q_3,q_2)_{G_0}$\\[3pt]
1&0&$(T_1,p_0,p_3)_{C_\pm}\xrightarrow{1}
                  (U_\pm,q_0,q_3)_{G_1}$\\[3pt]
1&1&$(T_1,p_3,p_2)_{C_\pm}\xrightarrow{RAR}
                  (U_\pm,q_1,q_0)_{G_1}$\\[3pt]
1&2&$(T_1,p_2,p_1)_{C_\pm}\xrightarrow{RAPR}
                  (U_\pm,q_2,q_1)_{G_1}$\\[3pt]
1&3&$(T_1,p_1,p_0)_{C_\pm}\xrightarrow{RPR}
                  (U_\pm,q_3,q_2)_{G_1}$\\
\bottomrule
\end{tabular}
\medskip
\caption{The sixteen triangular face pairings. Each row is used
once with $+$ and once with $-$.
The arrow labels give the maps on the actual pieces: $h$ in the
first region and $RhR$ in its $R$-image. The ordered triples use
the local labels and specify the maps on the assembled octahedra.}
\label{tab:octahedral-pairings}
\end{table}

\begin{proposition}\label{prop:linkidentification}
The quotient of the four octahedra by
Table~\ref{tab:octahedral-pairings} is homeomorphic to
$S^3\setminus L12n2256$. It carries a complete hyperbolic metric
with six torus cusps and volume four times that of a regular ideal
octahedron.
\end{proposition}
\begin{proof}
Subdivide each octahedron along its apex diagonal and label the
sixteen tetrahedra by
\[
 \tau_{4i+k}=(T_0,T_1,p_k,p_{k+1}),
 \qquad
 \tau_{8+4i+k}=(U_+,U_-,q_k,q_{k+1})\subset G_i,
\]
where $i=0,1$ and $k=0,1,2,3$; the first family lies in $C_+$
for $i=0$ and in $C_-$ for $i=1$. Number local vertices in the
indicated order and faces by their opposite vertices.
\Needspace{9\baselineskip}
Let $[k]_4$ denote reduction modulo four. The gluing pattern is
\begin{equation}\label{eq:tetrahedral-gluing}
\renewcommand{\arraystretch}{1.3}
\begin{array}{c|c|c|c}
 \text{source}&\text{face}&\text{target}&\text{vertex images}\\\hline
 \tau_{4j+k}&2&\tau_{4j+[k+1]_4}&(0,1,3,2)\\[0.3ex]
 \tau_{4i+k}&1&\tau_{8+[k-1]_4}&(i,1-i,3,2)\\[0.3ex]
 \tau_{4i+k}&0&\tau_{12+[-k-2]_4}&(1-i,i,2,3),
\end{array}
\end{equation}
where $j,k=0,1,2,3$ and $i=0,1$; inverse maps are understood.
The first row pairs the new internal faces, and the last two
follow from Table~\ref{tab:octahedral-pairings}.
The triangulation defined by~\eqref{eq:tetrahedral-gluing} is
combinatorially isomorphic to
\texttt{Triangulation('L12n2256')} in SnapPy~3.3.2~\cite{SnapPy}.
Hence its ideal quotient is the stated link complement.

Equip the four octahedra with their regular ideal metrics. Their twelve
edge cycles each have length four, return both endpoints individually,
and have angle sum $2\pi$. Choose the symmetric horospheres at all
octahedral vertices. The face isometries identify their equal squares,
so there is no dilation around an edge or a peripheral loop.
The vertex links form six connected closed orientable surfaces
with Euler characteristic zero, hence six flat tori. Orientability
also follows from the identification with $M$.
Thus the metric is complete, and its volume is the sum of the four
octahedral volumes.
\end{proof}

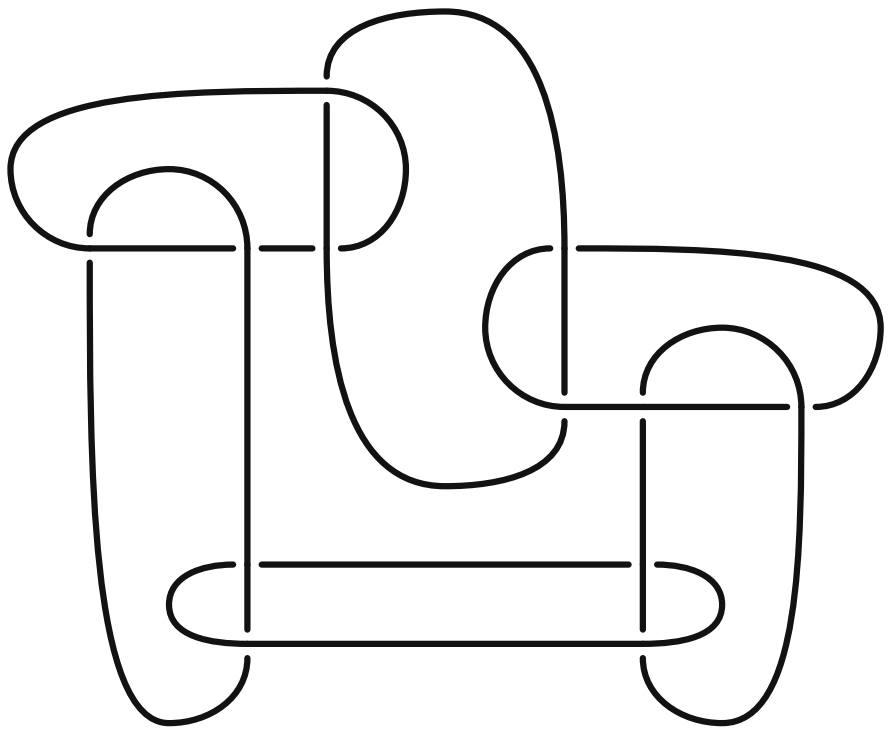
\begin{figure}[htbp]
\centering
\resizebox{.50\textwidth}{!}{%
\definecolor{linkcolor0}{rgb}{0.07, 0.07, 0.07}
\definecolor{linkcolor1}{rgb}{0.07, 0.07, 0.07}
\definecolor{linkcolor2}{rgb}{0.07, 0.07, 0.07}
\definecolor{linkcolor3}{rgb}{0.07, 0.07, 0.07}
\definecolor{linkcolor4}{rgb}{0.07, 0.07, 0.07}
\definecolor{linkcolor5}{rgb}{0.07, 0.07, 0.07}
\begin{tikzpicture}[line width=2.0, line cap=round, line join=round]
  \begin{scope}[color=linkcolor5]
    \draw (7.35, 1.87) .. controls (7.71, 1.87) and (8.08, 1.74) .. 
          (8.08, 1.42) .. controls (8.08, 1.06) and (7.62, 0.98) .. (7.19, 0.98);
    \draw (7.19, 0.98) .. controls (5.71, 0.98) and (4.23, 0.98) .. (2.75, 0.98);
    \draw (2.75, 0.98) .. controls (2.33, 0.98) and (1.87, 1.06) .. 
          (1.87, 1.42) .. controls (1.87, 1.74) and (2.23, 1.87) .. (2.59, 1.87);
    \draw (2.91, 1.87) .. controls (4.29, 1.87) and (5.66, 1.87) .. (7.03, 1.87);
    \draw (2.75, 0.82) .. controls (2.75, 0.38) and (2.33, 0.09) .. 
          (1.87, 0.09) .. controls (0.98, 0.09) and (0.98, 3.04) .. (0.98, 5.26);
    \draw (0.98, 5.58) .. controls (0.98, 6.01) and (1.40, 6.31) .. 
          (1.87, 6.31) .. controls (2.36, 6.31) and (2.75, 5.91) .. (2.75, 5.42);
    \draw (2.75, 5.42) .. controls (2.75, 4.23) and (2.75, 3.05) .. (2.75, 1.87);
    \draw (2.75, 1.87) .. controls (2.75, 1.62) and (2.75, 1.38) .. (2.75, 1.14);
    \draw (7.19, 3.80) .. controls (7.19, 4.24) and (7.62, 4.53) .. 
          (8.08, 4.53) .. controls (8.57, 4.53) and (8.97, 4.13) .. (8.97, 3.64);
    \draw (8.97, 3.64) .. controls (8.97, 2.07) and (8.97, 0.09) .. 
          (8.08, 0.09) .. controls (7.62, 0.09) and (7.19, 0.38) .. (7.19, 0.82);
    \draw (7.19, 1.14) .. controls (7.19, 1.38) and (7.19, 1.62) .. (7.19, 1.87);
    \draw (7.19, 1.87) .. controls (7.19, 2.40) and (7.19, 2.94) .. (7.19, 3.48);
    \draw (0.98, 5.42) .. controls (0.49, 5.42) and (0.09, 5.82) .. 
          (0.09, 6.31) .. controls (0.09, 7.19) and (2.07, 7.19) .. (3.64, 7.19);
    \draw (3.64, 7.19) .. controls (4.13, 7.19) and (4.53, 6.80) .. 
          (4.53, 6.31) .. controls (4.53, 5.84) and (4.24, 5.42) .. (3.80, 5.42);
    \draw (3.48, 5.42) .. controls (3.29, 5.42) and (3.10, 5.42) .. (2.91, 5.42);
    \draw (2.59, 5.42) .. controls (2.05, 5.42) and (1.52, 5.42) .. (0.98, 5.42);
    \draw (6.31, 3.64) .. controls (5.82, 3.64) and (5.42, 4.04) .. 
          (5.42, 4.53) .. controls (5.42, 4.99) and (5.71, 5.42) .. (6.15, 5.42);
    \draw (6.47, 5.42) .. controls (7.97, 5.42) and (9.86, 5.42) .. 
          (9.86, 4.53) .. controls (9.86, 4.07) and (9.57, 3.64) .. (9.13, 3.64);
    \draw (8.81, 3.64) .. controls (8.27, 3.64) and (7.73, 3.64) .. (7.19, 3.64);
    \draw (7.19, 3.64) .. controls (6.90, 3.64) and (6.60, 3.64) .. (6.31, 3.64);
    \draw (3.64, 7.35) .. controls (3.64, 7.91) and (4.33, 8.08) .. 
          (4.97, 8.08) .. controls (6.07, 8.08) and (6.31, 6.69) .. (6.31, 5.42);
    \draw (6.31, 5.42) .. controls (6.31, 4.88) and (6.31, 4.34) .. (6.31, 3.80);
    \draw (6.31, 3.48) .. controls (6.31, 2.92) and (5.62, 2.75) .. 
          (4.97, 2.75) .. controls (3.88, 2.75) and (3.64, 4.14) .. (3.64, 5.42);
    \draw (3.64, 5.42) .. controls (3.64, 5.96) and (3.64, 6.50) .. (3.64, 7.03);
  \end{scope}
\end{tikzpicture}
}
\caption{The six-component link \texttt{L12n2256}. The diagram is exported
from the SnapPy link table using PLink; the crossing information is
retained. Proposition~\ref{prop:linkidentification} identifies its
complement by the induced tetrahedral face pairings.}
\label{fig:linkdiagram}
\end{figure}

\begin{remark}[Chain-link conventions]\label{rem:chainconventions}
The link in Figure~\ref{fig:linkdiagram} has three positive and three
negative clasps. Parker's rotational chain $C_6$ has six identical
clasps, and $C_6^*$ reverses one clasp~\cite[slides~18--19]{ParkerTalk}.
In Neumann and Reid's notation these are $C(6,-3)$, $C(6,0)$ and
$C(6,-1)$, respectively~\cite[Section~5]{NR}. By their
Theorem~5.1(iii), the first two are arithmetic with invariant trace
fields $\mathbb Q(\ii)$ and $\mathbb Q(\sqrt{-15})$, whereas the
third is nonarithmetic. Thus the announced unfilled rotational-chain
example is a different manifold. This comparison does not address
fillings of larger chains. Our uniformization also has four faithful
rank-two peripheral images.
\end{remark}

\begin{proof}[Proof of Theorem~\ref{thm:main}]
By Lemma~\ref{lem:discrete} and
Proposition~\ref{prop:poincare-conditions}, $\Gamma_0$ is discrete and
torsion-free, with $\Gamma_0\cong\ZZ^2*\ZZ^2$. The boundary description
in Section~\ref{sec:comparison} and Propositions~\ref{prop:boundary-octahedra}
and~\ref{prop:linkidentification} identify the full manifold at infinity
with $S^3\setminus L12n2256$.

We show the ordinary set $\Omega=\Omega(\Gamma_0)$ is connected. By Lemma~\ref{lem:direct-fibres},
each point of $\mathcal D$ can be joined along a fibre to one of
the half-spaces $\operatorname{Im}z>a= \sqrt{2}$ and $\operatorname{Im}z<-a$.
Both half-spaces lie in $\mathcal F_\infty\cap\Omega$, are connected,
and are preserved by $H$. The curve $\gamma_{a,2}(\eta)$,
$\eta\in\RR$, joins them without meeting any boundary ball.
Since the $H$-translates of $\mathcal D$ cover the Ford boundary,
$\mathcal F_\infty\cap\Omega$ is connected. It meets its
$R$-translate along the principal sphere minus its contacts,
so its $\Gamma$-translates form a connected union, equal to
$\Omega$ by Section~\ref{sec:comparison}. Consequently the
covering $\Omega\to M=\Omega/\Gamma_0$ has deck group and holonomy image $\Gamma_0$.

To read the peripheral holonomy, return to the original Heisenberg
coordinates. Every principal ball lies in
$|\operatorname{Im}z|\le\sqrt2$. Each complementary half-space is
preserved by $H$, while a reduced word containing $R$ sends it into
a principal ball, by Lemma~\ref{lem:packing} and the inside/outside
exchange under $R$. Thus each half-space $\operatorname{Im}z>a$ and $\operatorname{Im}z<-a$ is precisely invariant
under $H$. On a plane
$\operatorname{Im}z=y$, the generators $A,P$ translate
$(\operatorname{Re}z,t)$ by the independent vectors
$(2\sqrt2,-4\sqrt2y)$ and $(0,4)$. Thus each half-space quotient
is a torus end with faithful holonomy $H$. Since $H<\Gamma_0$
and $[\Gamma:\Gamma_0]=2$, each of these ends has two lifts to
$M$. These are its four apex cusps. The remaining two cusps
come from the horizontal and vertical contact cycles; their
peripheral images are $\langle RA^{-1}RA\rangle$ and $\langle (PR)^2\rangle$
by Proposition~\ref{prop:poincare-conditions}. More explicitly, a small
truncation of a contact follows the same side-pairing cycle: the
horizontal loop has word $RA^{-1}RA$, and the vertical loop in
the parity cover has word $(PR)^2$. Both loops lie in their cusp
tori. The peripheral image therefore contains the displayed
generator, as well as being contained in its cyclic stabilizer.
Each image is infinite cyclic,
so the corresponding map from $\ZZ^2$ has kernel generated by
a primitive slope. This proves all assertions of the theorem.
\end{proof}

\end{document}